\documentclass[11pt,a4paper,reqno]{amsart}
\usepackage[margin=27mm,top=26mm,bottom=26mm,headheight=15pt,headsep=7mm,footskip=13pt]{geometry}
\usepackage{amsmath,amssymb,amsthm,mathtools,fancyhdr,xcolor}
\usepackage[T1]{fontenc}
\usepackage{lmodern}
\usepackage{microtype}
\usepackage{hyperref}
\definecolor{ink}{HTML}{174E66}
\hypersetup{colorlinks,linkcolor=ink,citecolor=ink,urlcolor=ink,
 pdftitle={Holomorphic eta quotients, zero-sum sequences and non-unique factorizations}}
\newtheorem{theorem}{Theorem}[section]
\newtheorem{lemma}[theorem]{Lemma}
\newtheorem{proposition}[theorem]{Proposition}
\newtheorem{corollary}[theorem]{Corollary}
\newtheorem{conjecture}{Conjecture}
\theoremstyle{remark}
\newtheorem{remark}[theorem]{Remark}
\numberwithin{equation}{section}
\newcommand{\Z}{\mathbb Z}
\newcommand{\N}{\mathbb N}
\newcommand{\ord}{\operatorname{ord}}
\newcommand{\lcm}{\operatorname{lcm}}
\newcommand{\supp}{\operatorname{supp}}
\newcommand{\wt}{\operatorname{wt}}
\newcommand{\lev}{\operatorname{lev}}
\title{Holomorphic eta quotients, zero-sum sequences and non-unique factorizations}
\author[W. Yang]{Nancy S.S. Gu \and Wenkai Yang}

\address{Center for Combinatorics, LPMC, Nankai University, Tianjin 300071, P.R. China}
\email{gu@nankai.edu.cn}
\address{Center for Combinatorics, Nankai University, Tianjin 300071, P.R. China}
\email{9820250116@nankai.edu.cn}
\date{}
\subjclass[2020]{Primary 11F20; Secondary 11B50, 20K01, 20M14}

\keywords{Holomorphic eta quotients, zero-sum sequences, non-unique factorizations, sets of lengths}

\begin{document}
\begin{abstract}
Cusp orders identify the monoid of holomorphic eta quotients on $\Gamma_0(N)$ with a monoid of labelled zero-sum sequences over a finite abelian group.
We prove two conjectures on irreducibility that Bhattacharya posed in 2014 and disprove two others that he stated in 2026.
For any integers $2\le a<b$, the monoid of all holomorphic eta quotients contains an element with exactly two factorizations into irreducibles, of lengths $a$ and $b$.
This monoid admits no transfer homomorphism to a Krull monoid.
\end{abstract}

\addtolength{\skip\footins}{0pt minus 2pt}
\maketitle

\section{Introduction}

For $\operatorname{Im}z>0$ let $q=e^{2\pi iz}$ and let $\eta(z)=e^{\pi iz/12}\prod_{j\ge1}(1-q^j)$ be the Dedekind eta function.
For each positive integer $d$ let $\eta_d(z)=\eta(dz)$.
For a positive integer $N$ we consider the eta quotients
\[
 f_x=\prod_{d\mid N}\eta_d^{x_d},\qquad x_d\in\Z .
\]
These products are normalized so that the first nonzero term at infinity is $q^{\sum_{d\mid N}dx_d/24}$, where $q^r=e^{2\pi irz}$ for $r\in\mathbb Q$.
The cusps of $\Gamma_0(N)=\{\bigl(\begin{smallmatrix}a&b\\c&d\end{smallmatrix}\bigr)\in\mathrm{SL}_2(\Z):N\mid c\}$ are its orbits on $\mathbb Q\cup\{\infty\}$.
Since $\eta$ has no zeros in the upper half-plane, $f_x$ is holomorphic if and only if its orders at all cusps of $\Gamma_0(N)$ are nonnegative.
In this case $f_x$ is a modular form of weight $k=\wt(f_x)=\frac12\sum_{d\mid N}x_d$ with the multiplier induced by $\eta$ \cite[Section~1]{B26}.
Thus for each $\gamma=\bigl(\begin{smallmatrix}a&b\\c&d\end{smallmatrix}\bigr)\in\Gamma_0(N)$ the function $(cz+d)^{-k}f_x((az+b)/(cz+d))$ is a constant multiple of $f_x(z)$.
We consider only factorizations into holomorphic eta quotients, with no prescribed weight or multiplier for the factors.
For $f_x\ne1$ the exact level is $\lev(f_x)=\lcm\{d:d\mid N,\ x_d\ne0\}$ and the scale is $\gcd\{d:d\mid N,\ x_d\ne0\}$.
We call $f_x$ primitive if its scale is one.
If the scale is $r$, the corresponding primitive eta quotient is $f_x(z/r)=\prod_{d\mid N,\,r\mid d}\eta_{d/r}(z)^{x_d}$.

Let $H_N$ denote the multiplicative monoid of holomorphic eta quotients of exact levels dividing $N$, including $1$, and let $H_\infty=\bigcup_{N\ge1}H_N$.
In either monoid $1$ is the only unit, and a nonunit is an atom if it cannot be expressed as a product of two nonunits.
A factorization is an unordered product of atoms in the monoid under consideration, and its length is the number of atoms counted with multiplicity.
We call the atoms of $H_\infty$ \emph{irreducible} or \emph{globally irreducible} eta quotients.
Global divisibility and factorization refer to $H_\infty$, where the levels of the factors are unrestricted.
In a factorization of $f\in H_N$ at a multiple of $N$, exponents of $\eta_d$ with $d\nmid N$ may cancel.
For instance, $\eta_1\cdot\eta_1$ is the only factorization of $\eta_1^2$ in $H_1$, whereas $(\eta_1^2/\eta_2)\cdot\eta_2$ is a second factorization in $H_2$.

For an eta quotient $f$ from string theory, $f^p$ has one factorization in $H_8$ and nine in $H_{8p}$ for every odd prime $p$ (Proposition~\ref{prop:chl}).
Remark~\ref{rem:lattices-percolation} compares flatness factors in lattice coding and estimates the probability that neither colour crosses a thin annulus in critical percolation.

In 1991 Mersmann proved Zagier's conjecture that there are only finitely many primitive irreducible holomorphic eta quotients of prescribed weight \cite[Sections~1 and~4]{BF}.
Bhattacharya proved that only finitely many irreducible holomorphic eta quotients have exact level $N$ \cite[Corollary~1(b)]{B19}.
For a prime power $N$, he showed that a holomorphic eta quotient of exact level $N$ is irreducible if and only if it is an atom of $H_N$ \cite[Corollary~4]{B21}.
For arbitrary $N$ we describe all divisors in $H_N$ by their cusp orders and study how the factorizations change at multiples of $N$.

For $f_x\in H_N$ and $t\mid N$ let $y_t$ be $24$ times the common order of $f_x$ at the cusps $a/t$ of $\Gamma_0(N)$ with $\gcd(a,t)=1$.
The cusp order matrix $A_N$ in \eqref{eq:cusp} maps the exponent column $x$ to $y=(y_t)_{t\mid N}$.
We call $f_x$ \emph{cuspidal} if $y_t>0$ for every $t\mid N$ and \emph{axial} at level $N$ if $y_t>0$ for exactly one $t\mid N$.
Let $\tau(N)$ be the number of positive divisors of $N$.

In Section~\ref{sec:model} we associate to each denominator $t$ an element $g_t$ of a finite abelian group $G_N$.
The sequence for $f_x$ contains $y_t$ terms equal to $g_t$ with label $t$, and distinct labels may represent the same group element.
By Theorem~\ref{thm:dictionary}, the orders $c_t/24$ with integers $0\le c_t\le y_t$ determine a divisor of $f_x$ in $H_N$ if and only if the corresponding subsequence has sum $\sum_{t\mid N}c_tg_t=0$.
An atom of $H_N$ corresponds to a minimal zero-sum sequence, that is, a nonempty zero-sum sequence with no nonempty proper zero-sum subsequence.
Factorizations of length $\ell$ correspond to partitions into $\ell$ minimal zero-sum subsequences.
For the structure of long minimal zero-sum sequences, see Gao and Geroldinger \cite{GG99,GG02,GG06}.

The normalized Fricke involution $W_N\colon H_N\to H_N$ replaces each $\eta_d$ by $\eta_{N/d}$, so $W_N f_x=\prod_{d\mid N}\eta_{N/d}^{x_d}$ \cite[(2.1)]{B26}.
The order of $W_N f_x$ at denominator $t$ is $y_{N/t}/24$ (Section~\ref{sec:model}).
We call $f_x$ a \emph{Fricke eigenform} at level $N$ if $W_N f_x=f_x$, equivalently, if $x_d=x_{N/d}$ for every $d\mid N$.

Bhattacharya posed equivalent forms of Conjectures~\ref{conj:cube} and~\ref{conj:axial} in his 2014 doctoral thesis.
We follow the numbering in his 2026 preprint \cite[pp.~25--26]{B26}.

\begin{conjecture}\label{conj:fricke}\textup{\cite[Conjecture~1]{B26}}
Let $n$ be a positive odd integer.
No primitive irreducible holomorphic eta quotient of exact level $2^n$ is a Fricke eigenform.
\end{conjecture}

\begin{conjecture}\label{conj:cube}\textup{\cite[Conjecture~6.6]{B14}}
For every prime $p$, there is no primitive irreducible holomorphic eta quotient of exact level $p^3$.
\end{conjecture}

\begin{conjecture}\label{conj:tensor}\textup{\cite[Conjecture~3]{B26}}
Let $M$ and $N$ be coprime positive integers.
If $f_x=\prod_{d\mid M}\eta_d^{x_d}\in H_M$ and $f_y=\prod_{\delta\mid N}\eta_\delta^{y_\delta}\in H_N$ are irreducible, then so is the eta quotient
\[
 f_x\circledast f_y=\prod_{d\mid M}\prod_{\delta\mid N}\eta_{d\delta}^{x_dy_\delta}.
\]
\end{conjecture}

\begin{conjecture}\label{conj:axial}\textup{\cite[Conjecture~5.7]{B14}}
For every positive integer $N$, exactly $\tau(N)$ axial holomorphic eta quotients on $\Gamma_0(N)$ are irreducible.
\end{conjecture}

We disprove Conjectures~\ref{conj:fricke} and~\ref{conj:tensor} and prove Conjectures~\ref{conj:cube} and~\ref{conj:axial}.
\begin{enumerate}
\item For odd $n\ge1$, a primitive irreducible Fricke eigenform of exact level $2^n$ exists in $H_{2^n}$ if and only if $n\ge9$ (Theorem~\ref{thm:fricke-family}).
For every odd $n\ge9$ there is a cuspidal counterexample to Conjecture~\ref{conj:fricke}.
\item For every prime $p$ and every $f\in H_{p^3}$ there exist $g,h\in H_{p^2}$ with $f(z)=g(z)h(pz)$ (Theorem~\ref{thm:split}).
If $f$ is primitive of exact level $p^3$, both $g$ and $h$ are nonconstant.
\item Theorem~\ref{thm:counter} disproves Conjecture~\ref{conj:tensor} with two irreducible forms of exact levels $3^6$ and $5^4$ whose product under $\circledast$ decomposes nontrivially in $H_{3^6\cdot5^4}$.
For every $k\ge1$ there are infinitely many counterexamples at coprime levels with both weights greater than $k$ (Corollary~\ref{cor:many-tensor}).
\item Each label $t\mid N$ supports exactly one minimal zero-sum sequence.
Theorem~\ref{thm:tensor} proves that all $\tau(N)$ corresponding axial atoms of $H_N$ are globally irreducible.
\end{enumerate}

Let $M,N$ be coprime and let $f_x\in H_M$ and $f_y\in H_N$ be irreducible.
If $f_x\circledast f_y$ decomposes nontrivially in $H_{MN}$, then some power of $f_x$ has distinct factorizations in $H_M$ and some power of $f_y$ has distinct factorizations in $H_N$ (Proposition~\ref{prop:row-obstruction}).
If $f_x$ is axial at level $M$ or has weight $1/2$, then $f_x\circledast f_y$ is globally irreducible (Theorem~\ref{thm:tensor}).

Let $\mathsf L_\infty(f)$ be the set of factorization lengths of $f\in H_\infty$.
For each irreducible $U$ and prime $q\nmid\lev(U)$ we have $\{2,q\}\subseteq\mathsf L_\infty(U^q)$ by Theorem~\ref{thm:tensor}.
For $q>2$ this yields two lengths without excluding further factorizations.
Geroldinger and Schmid \cite[Theorem~3.3]{GS18} realized each pair of lengths $2\le a<b$ with exactly two factorizations in a suitable numerical monoid.

The distance between two factorizations is the larger of their lengths after cancellation of all common irreducible factors.
The catenary degree $\mathsf c_\infty(f)$ is the smallest integer $b\ge0$ such that any two factorizations of $f$ can be joined by a chain of factorizations of $f$ with successive distances at most $b$.
If $f$ has exactly two factorizations of lengths $a<b$, their distance equals $\mathsf c_\infty(f)$.
After cancellation neither product is empty, and the shorter one cannot consist of a single irreducible since the longer one has at least two factors.
Hence $\mathsf c_\infty(f)\ge b-a+2$.
We prove that equality is possible for every pair $2\le a<b$.

\begin{theorem}\label{thm:main}
For all integers $2\le a<b$, there exists $f\in H_\infty$ with exactly two factorizations up to order such that
\[
 \mathsf L_\infty(f)=\{a,b\}\qquad\text{and}\qquad
 \mathsf c_\infty(f)=b-a+2 .
\]
\end{theorem}

New factorizations may appear at higher levels.
For example, $\eta_1^2\eta_3^2$ has only the lengths $2$ and $4$ in $H_3$ and also has length $3$ in $H_{18}$ (Remark~\ref{rem:example} and Proposition~\ref{prop:bridge}).
For $m=b-a$ and $r=2\max\{2,m\}$, Theorem~\ref{thm:rigidity} yields $F\in H_{2^r}$ with exactly two factorizations of lengths $2$ and $m+2$ and no common irreducible factor.
Every global divisor of $F$ belongs to $H_{2^r}$.
By Theorem~\ref{thm:separation}, multiplication by $\eta_q$ for a sufficiently large prime $q$ adds one to each length and preserves the number of factorizations and the catenary degree.
We repeat this step $a-2$ times, each time with a new sufficiently large prime.

By Theorem~\ref{thm:dictionary}, $H_N$ is a Krull monoid with divisor class group $G_N$.
Its block homomorphism \cite[Lemma~3.2]{GK21} forgets the labels and preserves sets of lengths \cite[Proposition~4.5]{GZ20}.
On the powers of each nonunit the ratio of maximal to minimal length stays bounded in a Krull monoid and tends to infinity in $H_\infty$ (Theorem~\ref{thm:nontransfer}).
Thus no homomorphism from $H_\infty$ to a Krull monoid preserves sets of lengths, which rules out a transfer homomorphism.

\section{Cusp orders and zero-sum sequences}\label{sec:model}

Let $\N$ be the set of positive integers, $\N_0=\N\cup\{0\}$ and $\mathcal D_N$ the set of positive divisors of $N$.
The exponents of an eta quotient are unique.
Suppose that $f_x=1$.
Then $\sum_{d\mid N}dx_d=0$.
If $x\ne0$, let $d=\min\{j\in\mathcal D_N:x_j\ne0\}$.
Then $f_x=1-x_dq^d+O(q^{d+1})$, a contradiction.
Multiplication adds exponent vectors after extension by zeros to a common level.
We denote the exact level of $f$ by $\lev(f)$, with $\lev(1)=1$.

Each cusp of $\Gamma_0(N)$ has a representative $a/t$ with $t\mid N$ and $\gcd(a,t)=1$.
Let $\gamma=\bigl(\begin{smallmatrix}a&b\\t&d\end{smallmatrix}\bigr)\in\mathrm{SL}_2(\Z)$ and let $w_t=N/\gcd(t^2,N)$ be the width of this cusp.
For $k=\wt(f_x)$ the order $\ord_{a/t}(f_x)$ is the smallest exponent in the expansion of $(tz+d)^{-k}f_x(\gamma z)$ in powers of $e^{2\pi iz/w_t}$, where $\gamma z=(az+b)/(tz+d)$.
The exponent may be fractional.
The order of $f_x$ at $a/t$ depends only on $t$ \cite[(1.3)--(1.4)]{B26}.
The cusp order matrix $A_N$ has entries $A_N(t,d)=24\ord_{a/t}(\eta_d)$ for $t,d\mid N$.
For $y_t=24\ord_{a/t}(f_x)$, the order formula \cite[(1.3)]{B26} reads
\begin{equation}\label{eq:cusp}
 y=A_Nx,\qquad A_N(t,d)=\frac{N\gcd(t,d)^2}{d\gcd(t^2,N)}
 \quad (t,d\mid N).
\end{equation}
Thus $f_x\in H_N$ if and only if $y\ge0$, and $f_x$ is cuspidal if and only if $y_t>0$ for all $t\mid N$.
Inequalities between vectors or matrices are understood entrywise.
For each $d\mid N$ we have $\gcd(t,d)=\gcd(\gcd(t,N),d)$.
Thus by \eqref{eq:cusp}, $f_x$ is holomorphic if and only if $\sum_{d\mid N}x_d\gcd(t,d)^2/d\ge0$ for all $t\in\N$.
This condition is independent of the level at which we consider $f_x$.
Moreover, for $r\in\N$, $f_x(rz)$ is holomorphic if and only if $f_x(z)$ is holomorphic.
Indeed, for $a=\gcd(t,r)$ we have $\gcd(t,rd)=a\gcd(t/a,d)$, whence $\sum_{d\mid N}x_d\gcd(t,rd)^2/(rd)=(a^2/r)\sum_{d\mid N}x_d\gcd(t/a,d)^2/d$.
Conversely, replacing $t$ by $rt$ on the left yields $r\sum_{d\mid N}x_d\gcd(t,d)^2/d$.

In calculations with $A_{p^n}$, where $p$ is prime and $n\ge1$, we index the rows, columns and corresponding vectors by $0,\ldots,n$ in order of the divisors $1,p,\ldots,p^n$.
Thus $x_i$ is the exponent of $\eta_{p^i}$ and $y_i$ is the multiplicity at denominator $p^i$.
The endpoint indices $0,n$ correspond to the cusps $0,\infty$.
For general $N$ we order the divisors by their prime power components, with $p^n\Vert N$ denoting $p^n\mid N$ and $p^{n+1}\nmid N$.
Then \eqref{eq:cusp} yields
\[
 A_N=\bigotimes_{p^n\Vert N}A_{p^n},\qquad
 A_{p^n}=D_nT_n,\qquad
 D_n(i,i)=p^{\max(i,n-i)},\quad T_n(i,j)=p^{-|i-j|},
\]
where $D_n$ is diagonal and $A_1=(1)$.
For $i=n,n-1,\ldots,1$, subtracting $p^{-1}$ times row $i-1$ from row $i$ of $T_n$ yields an upper triangular matrix with diagonal $1,1-p^{-2},\ldots,1-p^{-2}$.
Hence $A_{p^n}$ is invertible for every prime power $p^n$, and so is $A_N$.

The weight of $f_x$ can be recovered from $y$.
Let $\varphi$ denote Euler's totient function and $\psi(N)=N\prod_{p\mid N}(1+1/p)$.
Then
\begin{equation}\label{eq:valence}
 \sum_{t\mid N}\varphi(\gcd(t,N/t))y_t
       =\psi(N)\sum_{d\mid N}x_d=2\psi(N)\wt(f_x).
\end{equation}
For $N=p^n$, multiplication of the row $(\varphi(p^{\min(i,n-i)}))_{i=0}^n$ by $D_n/\psi(p^n)$ yields $p/(p+1)$ at both ends and $(p-1)/(p+1)$ at each interior index.
For each $j$, the scalar product of the resulting row and column $j$ of $T_n$ is one, by summing the geometric progressions for $i<j$ and $i>j$.
Since $\varphi$ and $\psi$ are multiplicative, the tensor product formula for $A_N$ proves \eqref{eq:valence}.
For $1\ne f_x\in H_N$, we have $y\ge0$ and $y\ne0$, so $2\wt(f_x)$ is a positive integer and $1$ is the only unit.

Let $H=H_N$ or $H_\infty$.
For $a,f\in H$, we have $a\mid f$ in $H$ if and only if $f/a\in H$.
A decomposition $f=ab$ in $H$ is nontrivial if $a,b\ne1$.
In a factorization of $f$ into atoms of $H$ we disregard the order of the factors and count each atom with its multiplicity.
Every nonunit has such a factorization by induction on $2\wt(f)$, since $0<\wt(a),\wt(b)<\wt(f)$ for every nontrivial decomposition $f=ab$.

Let $G$ be a finite abelian group and let $C_n$ denote a cyclic group of order $n$.
For a sequence $S=g_1\cdot\ldots\cdot g_\ell$ over $G$, let $|S|=\ell$, $\sigma(S)=\sum_{i=1}^{\ell}g_i$ and $\supp(S)=\{g_1,\ldots,g_\ell\}$.
We regard sequences as unordered and denote concatenation by multiplication.
Thus $S^k$ is the product of $k$ sequences equal to $S$, and $g^{[k]}$ is the sequence of length $k$ all of whose terms are $g$.
For a subsequence $T\mid S$, the complementary subsequence is $ST^{-1}$.
The empty sequence $1$ has length and sum zero.
For a map $\pi$ defined on $G$ let $\pi(S)=\pi(g_1)\cdot\ldots\cdot\pi(g_\ell)$.
We call $S$ a zero-sum sequence if $\sigma(S)=0$, and a zero-sum free sequence if $\sigma(T)\ne0$ for every nonempty $T\mid S$.
A nonempty zero-sum sequence is minimal if no nonempty proper subsequence has sum zero.

For $t\mid N$ let $e_t$ be the corresponding standard basis vector of $\Z^{\mathcal D_N}$.
When the entries of a vector are indexed by $0,\ldots,n$ at level $p^n$, $e_i$ denotes the basis vector at position $i$.
Let
\[
 L_N=A_N\Z^{\mathcal D_N},\qquad G_N=\Z^{\mathcal D_N}/L_N,\qquad
 g_t=e_t+L_N,\qquad G_0(N)=\{g_t:t\mid N\}.
\]
Since $A_N$ is invertible, $G_N$ is a finite abelian group of order $|\det A_N|$.
For $y\in\N_0^{\mathcal D_N}$ let $S_y=\prod_{t\mid N}g_t^{[y_t]}$, where the terms $g_t$ carry the label $t$.
If $t\ne t'$ and $g_t=g_{t'}$, we still count the multiplicities $y_t$ and $y_{t'}$ separately.
Thus $S_c\mid S_y$ means that $0\le c_t\le y_t$ for all $t\mid N$.
The support and sum in $G_N$ are $\supp(S_y)=\{g_t:y_t>0\}$ and $\sigma(S_y)=\sum_{t\mid N}y_tg_t=[y]=y+L_N$.
We call $S_y$ \emph{pure} if exactly one label has positive multiplicity.

We recall the divisor theory criterion for Krull monoids \cite[Definitions~2.4.1 and~2.4.9, Theorem~2.4.8]{GHK}.
The free abelian monoid on a set $P$ consists of all finite unordered sequences over $P$ under concatenation, with basis $P$.
A homomorphism $\varphi$ into a free abelian monoid is a divisor homomorphism if it reflects divisibility, that is, $\varphi(a)\mid\varphi(b)$ implies $a\mid b$.
It is a divisor theory if, in addition, every basis element of the free abelian monoid is the gcd of finitely many elements of the image.
A commutative cancellative monoid is a Krull monoid if and only if it admits a divisor theory.
The divisor class group is the quotient of the group of differences of the free abelian monoid by the group of differences of the image.
The classes containing prime divisors are precisely the classes of the basis elements.

\begin{theorem}\label{thm:dictionary}
The map $f_x\mapsto S_{A_Nx}$ is an isomorphism from $H_N$ onto the monoid of zero-sum sequences on the classes $g_t$ labelled by $t\mid N$.
Divisors correspond to zero-sum subsequences, atoms to minimal zero-sum sequences and factorizations to partitions into minimal zero-sum subsequences.
The correspondence preserves common factors with their multiplicities.
Moreover, $H_N$ is a Krull monoid with divisor class group $G_N$, and $G_0(N)$ is the set of classes containing prime divisors.
\end{theorem}
\begin{proof}
For $c\in\N_0^{\mathcal D_N}$ we have $\sigma(S_c)=0$ if and only if $c\in L_N$, that is, $A_N^{-1}c\in\Z^{\mathcal D_N}$.
Thus each labelled zero-sum sequence $S_c$ determines a unique $f_{A_N^{-1}c}\in H_N$.
Since $A_N(x+x')=A_Nx+A_Nx'$, multiplication in $H_N$ corresponds to concatenation of sequences.
Now let $y=A_Nx$ and let $S_c\mid S_y$ with $\sigma(S_c)=0$.
Then $0\le c\le y$, and both $z=A_N^{-1}c$ and $x-z=A_N^{-1}(y-c)$ are integral.
Hence $f_z,f_{x-z}\in H_N$ and
\[
                   f_x=f_z f_{x-z},\qquad S_y=S_c S_{y-c}.
\]
Conversely, if $f_z\mid f_x$ in $H_N$, then $c=A_Nz$ satisfies $0\le c\le y$ and $\sigma(S_c)=0$.
The decomposition is nontrivial if and only if $c\notin\{0,y\}$.
Thus $f_x$ is an atom if and only if $S_y$ is a minimal zero-sum sequence.
In a partition of $S_y$ each part determines a unique factor, so common parts of two partitions correspond to common factors with the same multiplicities.

It remains to verify that $f_x\mapsto A_Nx$ is a divisor theory.
We have seen that the map into $\N_0^{\mathcal D_N}$ reflects divisibility and has image $L_N\cap\N_0^{\mathcal D_N}$.
For each $t\mid N$ let $m_{t,N}=\ord(g_t)$, so that $m_{t,N}e_t$ belongs to the image.
Each row of $A_N$ has an entry equal to one.
Indeed, $A_{p^n}(i,0)=1$ for $2i\ge n$ and $A_{p^n}(i,n)=1$ for $2i\le n$, and the entries multiply under tensor products.
The gcd of a column with $t$-entry one and the vector $m_{t,N}e_t$ is their componentwise minimum $e_t$.
Every vector in $L_N$ becomes nonnegative on adding suitable nonnegative multiples of the $m_{t,N}e_t$.
Hence the group of differences of the image is $L_N$, the divisor class group is $G_N$, and the classes of the basis elements form $G_0(N)$.
\end{proof}

For a nonempty subset $G_0$ of a finite abelian group $G$, the Davenport constant $\mathsf D(G_0)$ is the maximum length of a minimal zero-sum sequence $S$ over $G$ with $\supp(S)\subseteq G_0$.
In any ordering of $S$, the partial sums of lengths $0,\ldots,|S|-1$ are distinct, since two equal partial sums would yield a nonempty proper zero-sum subsequence.
Thus $\mathsf D(G_0)\le\mathsf D(G)\le |G|$.

By Theorem~\ref{thm:dictionary},
\[
 \max_{f_x\text{ an atom of }H_N}\ \sum_{t\mid N}24\ord_{1/t}(f_x)
 =\mathsf D(G_0(N))\le\mathsf D(G_N).
\]
Indeed, for $y=A_Nx$ the sum on the left equals $|S_y|=\sum_{t\mid N}y_t$, with each cusp denominator counted once.
Forgetting the labels preserves minimality.
For each $g\in G_0(N)$ the multiplicity of $g$ in an unlabelled subsequence is at most $\sum_{t\mid N,\,g_t=g}y_t$.
We can therefore distribute this multiplicity among the labels $t$ with $g_t=g$, using each $t$ at most $y_t$ times, and recover a subsequence of $S_y$ of the same length and sum.
Conversely, assigning to each $g\in G_0(N)$ a label $t\mid N$ with $g_t=g$ lifts every minimal zero-sum sequence over $G_0(N)$ to a labelled one of the same length.

Let $\mathsf Z(f)$ denote the set of factorizations of $f$ and $\mathsf L(f)=\{|z|:z\in\mathsf Z(f)\}$ its set of lengths, where $|z|$ is the number of factors counted with multiplicity.
The only factorization of $1$ is empty, so $\mathsf L(1)=\{0\}$.
For zero-sum sequences, with or without labels, we use the same notation, with $|z|$ the number of minimal zero-sum subsequences in the partition.
A subscript indicates the ambient level.
More generally, for a monoid $H$ with unit group $H^\times$, $\mathsf L_H(f)$ consists of all $\ell\in\N_0$ such that $f=\varepsilon U_1\cdot\ldots\cdot U_\ell$ with $\varepsilon\in H^\times$ and $U_1,\ldots,U_\ell$ atoms of $H$.
For $z,z'\in\mathsf Z(f)$, let $k$ be the number of common atoms, each counted with the smaller of its two multiplicities.
The distance between $z$ and $z'$ is $\max\{|z|,|z'|\}-k$.
The catenary degree $\mathsf c(f)$ is the smallest $b\in\N_0$ such that any two factorizations of $f$ can be joined by a chain in $\mathsf Z(f)$ with successive distances at most $b$.
The correspondence in Theorem~\ref{thm:dictionary} preserves distances and hence catenary degrees.
The labels are essential even for $N=2$, where $g_1=g_2$ in $G_2\simeq C_3$.
The partitions $(3,0)+(0,3)$ and $(2,1)+(1,2)$ of $(3,3)$ have distance two, but both reduce to the same partition into two sequences $g_1^{[3]}$ if we disregard the labels.

\begin{remark}\label{rem:example}
For $N=3$ the sequence associated to $F=\eta_1^2\eta_3^2$ has length $16$, whereas the factorizations of $F$ in $H_3$ have lengths $2$ and $4$.
Indeed, $A_3(2,2)^{\mathsf T}=(8,8)^{\mathsf T}$ and
\[
 A_3=\begin{pmatrix}3&1\\1&3\end{pmatrix},\qquad
 A_3^{-1}\binom ab=\frac18\binom{3a-b}{3b-a}.
\]
Thus $(a,b)\in L_3$ if and only if $a\equiv3b\bmod8$.
It follows that $G_3=\langle g_1\rangle\simeq C_8$ and $g_3=-3g_1$.
For $1\le b\le7$ the solutions $(a,b)$ with $0\le a<8$ are $(3,1)$, $(6,2)$, $(1,3)$, $(4,4)$, $(7,5)$, $(2,6)$ and $(5,7)$.
Only $(3,1)$ and $(1,3)$ are minimal in the componentwise order.
If $a\ge8$ or $b\ge8$, the sequence contains a pure zero-sum subsequence with multiplicities $(8,0)$ or $(0,8)$.
Hence the only other minimal zero-sum sequences are these two pure sequences.
The four minimal zero-sum sequences have lengths $4,4,8,8$, so $\mathsf D(G_0(3))=\mathsf D(G_3)=\mathsf D(C_8)=8$.
The partitions of $(8,8)$ and the corresponding factorizations of $F$ are
\[
\begin{array}{rclcl}
(8,8)&=&(8,0)+(0,8)&\longleftrightarrow&
    \dfrac{\eta_1^3}{\eta_3}\cdot\dfrac{\eta_3^3}{\eta_1}\\[6pt]
 &=&2(3,1)+2(1,3)&\longleftrightarrow&
    \eta_1\cdot\eta_1\cdot\eta_3\cdot\eta_3 .
\end{array}
\]
A pure part exhausts one label, so the other part must also be pure.
If there are $r$ parts $(3,1)$ and $s$ parts $(1,3)$ and no pure part, then $3r+s=r+3s=8$, whence $r=s=2$.
The two partitions have no common part, so $\mathsf L_3(F)=\{2,4\}$ and $\mathsf c_3(F)=4$.
\end{remark}

An eta quotient $f_x\in H_N$ is \emph{axial} at level $N$ if $A_Nx=ae_t$ for some $t\mid N$ and $a\in\N$.
Since $\ord(g_t)=m_{t,N}$, the only pure minimal zero-sum sequence at $t$ is $g_t^{[m_{t,N}]}$.
Thus $m_{t,N}\mid a$ and $f_x=f_{b_{t,N}}^{a/m_{t,N}}$ with axial generator $f_{b_{t,N}}$, where $b_{t,N}=m_{t,N}A_N^{-1}e_t$ \cite[(4.1)--(4.8)]{B19}.
If an integer $d>1$ divided every entry of $b_{t,N}$, then $A_N(b_{t,N}/d)=(m_{t,N}/d)e_t\in L_N$, contrary to the definition of $m_{t,N}$.
Thus $b_{t,N}$ is a primitive integral column, meaning that its entries have gcd one.
The scale of $f_{b_{t,N}}$ is the gcd of the divisors $d\mid N$ indexing its nonzero exponents.
For example, $b_{p^2,p^2}=(0,-1,p)^{\mathsf T}$ corresponds to $\eta_{p^2}^p/\eta_p$ of scale $p$.

For $N=p^n$ the multiplicities at $1$ and $p^n$ determine each interior multiplicity modulo the order of the corresponding class.

\begin{theorem}\label{thm:eta-smith}
Let $N=p^n$ with $n\ge1$, $K=p^2-1$ and $h_i=\min(i,n-i)$ for $0\le i\le n$.
Then
\[
 A_N^{-1}=\frac{1}{p^nK}\,B_n\operatorname{diag}(p^{h_0},\ldots,p^{h_n}),
 \qquad m_{p^i,N}=
 \begin{cases}
 Kp^{n-1},&i=0,n,\\
 Kp^{n-h_i},&0<i<n ,
 \end{cases}
\]
where $B_n$ is tridiagonal with diagonal entries $p^2$ at the two ends and $p^2+1$ elsewhere, and with entries $-p$ immediately above and below the diagonal.
Furthermore
\[
                  G_N\simeq C_K\oplus\bigoplus_{i=1}^{n-1}C_{Kp^{n-h_i}}.
\]
For arbitrary $N$ and $t\mid N$ we have $m_{t,N}=\prod_{p^n\Vert N}m_{\gcd(t,p^n),p^n}$ and $b_{t,N}=\bigotimes_{p^n\Vert N}b_{\gcd(t,p^n),p^n}$.
An integral diagonal form for $A_N$ is obtained by tensoring the local diagonal forms, each of which has one additional entry equal to one.
\end{theorem}

\begin{proposition}\label{prop:endpoint-test}
For $N=p^n$ and $K=p^2-1$, let $c\in\Z^{n+1}$, $s=c_n$ and $b=c_0$.
Then $c\in L_N$ if and only if
\begin{equation}\label{eq:ends}
 b\equiv p^n s\pmod K,\qquad
 c_i\equiv p^{h-i}s+p^{h-(n-i)}b-p^{h+i}s\pmod{Kp^h}
 \quad(0<i<n),
\end{equation}
where $h=\max(i,n-i)$ in the congruence for $c_i$.
In particular, if $b,s\in\N_0$ and $b\equiv p^ns\pmod K$, then there is a unique zero-sum sequence $S_c$ with $c_0=b$, $c_n=s$ and $0\le c_i<m_{p^i,N}$ for $0<i<n$.
\end{proposition}
\begin{proof}[Proof of Theorem~\ref{thm:eta-smith} and Proposition~\ref{prop:endpoint-test}]
First we determine $A_N^{-1}$ and the orders $m_{p^i,N}$.
Multiplication of $T_n=(p^{-|i-j|})_{i,j=0}^n$ by the tridiagonal matrix $B_n$ yields $T_nB_n=K\,\mathrm{Id}$.
The inverse formula follows from $A_N=D_nT_n$ and $D_n(i,i)p^{h_i}=p^n$.
Since $ag_t=0$ means $ae_t\in L_N$, we have $m_{t,N}=\min\{a\in\N:aA_N^{-1}e_t\in\Z^{\mathcal D_N}\}$.
The entries in column $i$ of $B_n$ have gcd $p$ for $i=0,n$ and gcd $\gcd(p,p^2+1)=1$ for $0<i<n$.
Thus the denominator $Kp^{n-h_i}$ in column $i$ of the inverse reduces by a factor $p$ at either end and is unchanged in the interior.

Next we prove \eqref{eq:ends}.
If $c=A_Nx$ with $x\in\Z^{n+1}$, then $s=\sum_{j=0}^np^jx_j$ and $b=\sum_{j=0}^np^{n-j}x_j$.
Since $p^2\equiv1\bmod K$, we have $b\equiv p^ns\bmod K$.
For $0<i<n$ and $h=\max(i,n-i)$, we obtain
\[
 p^{h-i}s+p^{h-(n-i)}b-c_i
     =p^h\sum_{j=0}^np^{|i-j|}x_j\equiv p^{h+i}s\pmod{Kp^h}
\]
since $p^{|i-j|}\equiv p^{i+j}\bmod K$.
Conversely, suppose $c$ satisfies \eqref{eq:ends}.
For $x=se_0$ the endpoint entries of $A_Nx$ are $p^ns$ and $s$.
Adding $e_j-p^je_0$ to $x$ preserves the last entry of $A_Nx$ and changes the first by $p^{n-j}(1-p^{2j})$.
The changes for $j=1$ and $j=n$ have gcd $K$, since $\gcd(p^{n-1},\sum_{i=0}^{n-1}p^{2i})=1$.
Thus an integral linear combination of the two changes yields $b-p^ns$.
For the resulting $x$, the interior entries of $A_Nx$ agree with $c_i$ modulo $Kp^h$ by the necessity of \eqref{eq:ends}.
Since $A_Nb_{p^i,N}=Kp^he_i$, adding integral multiples of $b_{p^i,N}$ to $x$ adjusts each interior entry independently.
Hence $c\in L_N$.
For $b,s\ge0$ the unique representative of each residue in $[0,m_{p^i,N}-1]$ determines the asserted zero-sum sequence.

We now determine $G_N$.
For $b=s=0$, \eqref{eq:ends} reduces to $m_{p^i,N}\mid c_i$ for $0<i<n$.
Hence the subgroup generated by the interior classes is the direct sum $\bigoplus_{i=1}^{n-1}\langle g_{p^i}\rangle$.
Let $C_K=\langle g\rangle$.
By \eqref{eq:ends} the map $[c]\mapsto(b-p^ns)g$ is a well-defined homomorphism of $G_N$ onto $C_K$.
Its kernel contains the interior classes.
Conversely, if $b\equiv p^ns\bmod K$, we can subtract from $c$ an element of $L_N$ with the same endpoint entries, so $[c]$ belongs to the direct sum.
The class $p^{n-1}g_1$ at denominator one has order $K$ and maps to $p^{n-1}g$, a generator of $C_K$ since $\gcd(p,K)=1$.
Thus $\langle p^{n-1}g_1\rangle$ is a complement to the kernel.

For arbitrary $N$, the tensor product of the local primitive columns is primitive, since for every prime each column has an entry coprime to that prime.
The formula $A_N^{-1}=\bigotimes_{p^n\Vert N}A_{p^n}^{-1}$ therefore yields the asserted products for $m_{t,N}$ and $b_{t,N}$.
For $N=p^n$ the orders of the cyclic summands, arranged in nondecreasing order, are the nontrivial Smith factors of $A_N$ by the structure theorem for finite abelian groups.
There is one additional unit factor since $A_N$ has $n+1$ rows.
Tensoring the local unimodular equivalences yields the diagonal form for general $N$.
\end{proof}

For $f_x\in H_N$ and $y=A_Nx$, the cross number of $S_y$ is $\mathsf k(S_y)=\sum_{t\mid N}y_t/m_{t,N}$.
Let $a$ be a positive common multiple of the orders $m_{t,N}$.
For each $t\mid N$ the $ay_t$ terms with label $t$ in $S_y^a$ form $ay_t/m_{t,N}$ pure minimal zero-sum sequences.
The resulting partition of $S_y^a$ has $a\mathsf k(S_y)$ parts.
The corresponding axial generators have total weight $a\wt(f_x)$, whence
\begin{equation}\label{eq:cross}
 2\wt(f_x)=\sum_{t\mid N}\frac{y_t}{m_{t,N}}\,
 \varphi(\operatorname{rad}N)\varphi\bigl(\operatorname{rad}\gcd(t,N/t)\bigr),
\end{equation}
where $\operatorname{rad}N$ is the product of the distinct primes dividing $N$.
Indeed, $2\wt(f_{b_{t,N}})$ is the sum of the entries of $b_{t,N}$.
For $N=p^n$ the inverse formula yields $p-1$ for $t=1,p^n$ and $p^2+1-2p=(p-1)^2$ for $1<t<p^n$.
The sums multiply under tensor products, proving \eqref{eq:cross}.
In particular $\mathsf k(S_y)=2\wt(f_x)$ at every power of two.

The normalized Fricke involution $W_N$ agrees with the weight $k=\wt(f_x)$ transformation up to a nonzero scalar.
Indeed, the inversion formula $\eta(-1/z)=(-iz)^{1/2}\eta(z)$ with the principal square root yields
\[
 (-i\sqrt N\,z)^{-k}f_x\!\left(-\frac1{Nz}\right)
 =\left(\prod_{d\mid N}(N/d^2)^{x_d/4}\right)(W_N f_x)(z).
\]
Since both $W_N f_x$ and $f_x$ are normalized, the left side is a nonzero scalar multiple of $f_x(z)$ if and only if $W_N f_x=f_x$.
By uniqueness of the exponents this means $x_d=x_{N/d}$ for all $d\mid N$.
Let $J_N$ be the permutation matrix defined by $(J_Nv)_d=v_{N/d}$ for $d\mid N$.
Then $W_N f_x=f_{J_Nx}$, and $A_N(t,d)=A_N(N/t,N/d)$ by \eqref{eq:cusp}, so $A_NJ_N=J_NA_N$.
Thus the multiplicity vector of $W_N f_x$ is $A_NJ_Nx=J_Ny$.
Since $A_N$ is invertible, $W_N f_x=f_x$ if and only if $y_t=y_{N/t}$ for all $t\mid N$.

For a prime $p$ and $n\ge1$, Bhattacharya's eta quotient $\mathcal H_{p,n}$ in \cite[(2.2)]{B26} is $f_x$ with exponent column
\[
 x=p(e_1+e_{n-1})-(p-1)(e_0+e_n)+\sum_{j=1}^{n-1}a_je_j .
\]
For odd $n$ we have $a_j=(p-1)(p-2)$ for all $1\le j<n$.
For even $n$ we have $a_j=(p-1)^2-p$ for odd $j$ and $a_j=(p-1)^2+1$ for even $j$.
The irreducibility assertion is due to Bhattacharya \cite[Theorem~2]{B26}, and the endpoint multiplicities follow from \cite[(6.6)]{B26} and Fricke symmetry.

\begin{lemma}\label{lem:bhattacharya-ends}
Let $p$ be a prime, $n\ge1$, $f_x=\mathcal H_{p,n}$ and $u=A_{p^n}x$.
Then $u_0=u_n=1$ for even $n$ and $u_0=u_n=p+1$ for odd $n$.
If $n$ is even or if both $p$ and $n$ are odd with $n\ge5$, then $\mathcal H_{p,n}$ is irreducible.
\end{lemma}

When $\mathcal H_{p,n}$ is irreducible, its endpoint multiplicities determine the form.
Indeed, $S_u$ is minimal zero-sum with $u_0,u_n>0$, so $u_i<m_{p^i,p^n}$ for $0<i<n$.
Proposition~\ref{prop:endpoint-test} now determines $u$ and hence $x=A_{p^n}^{-1}u$.

For $j\in\N$ let $\mathcal M_j=\lcm\{\lev(f):f\text{ primitive and irreducible},\ 2\wt(f)\le j\}$.
This integer is finite by Mersmann's theorem \cite{BF}.

\begin{lemma}\label{lem:factor-levels}
Let $f$ be a nonconstant holomorphic eta quotient of exact level $N$.
\begin{enumerate}
\item\label{item:prime-level} If $N$ is a prime power and $f$ is reducible in $H_\infty$, then $f$ has a nontrivial decomposition in $H_N$ \cite[Corollary~4]{B21}.
\item\label{item:weight-level} If $2\wt(f)=k\ge2$, then $\lev(a)\mid\lcm(N,\mathcal M_{k-1})$ for every divisor $a$ of $f$ in $H_\infty$ \cite[Theorem~B]{B26}.
\end{enumerate}
\end{lemma}

For the factorizations in Sections~\ref{sec:global} and~\ref{sec:realize} we need the following consequences of Mersmann's classification \cite[Theorem~1]{B17}.
Every holomorphic eta quotient of weight $1/2$ and scale $r$ has the form $f_x(rz)$ with $f_x$ primitive.

\begin{lemma}\label{lem:half-weight}
Let $f_x$ be a primitive holomorphic eta quotient of weight $1/2$.
In this lemma $x_d$ denotes the exponent of $\eta_d$, with $x_d=0$ for $d\nmid\lev(f_x)$.
Then $x_1\ne0$, and $\lev(f_x)$ is odd only if $f_x=\eta_1$.
Moreover,
\[
\begin{aligned}
 x_1\ge2 &\quad\Longleftrightarrow\quad
 f_x\in\left\{\frac{\eta_1^2}{\eta_2},\frac{\eta_1^2\eta_6}{\eta_2\eta_3}\right\},\\
 x_3\ge2 &\quad\Longleftrightarrow\quad
 f_x=\frac{\eta_2\eta_3^2}{\eta_1\eta_6}.
\end{aligned}
\]
If $x_1=1$ and $f_x\ne\eta_1$, then $x_2\le-1$ and $x_3\le0$.
In this case $x_3=0$ implies $x_4=1$.
\end{lemma}

For the expansion in Section~\ref{sec:chl} we use two special cases of Jacobi's triple product \cite[(3.1) and Table~1]{B17}.
For $\operatorname{Im}z>0$ and $q=e^{2\pi iz}$ they are
\begin{equation}\label{eq:jacobi-eta}
 \frac{\eta_1^2}{\eta_2}=\sum_{j\in\Z}(-1)^j q^{j^2},
 \qquad
 \frac{\eta_2^2}{\eta_1}=q^{1/8}\sum_{j\ge0}q^{j(j+1)/2}.
\end{equation}

\section{Primitive eta quotients at prime power levels}
\label{sec:prime}

For $N=2^n$ the Fricke involution $W_N$ reverses the exponent column $x$ and the multiplicity vector $y=A_Nx$.
For $f_x\in H_N$ with $x_j=x_{n-j}$ for all $j$, the condition $x_0=x_n\ne0$ is equivalent to primitivity and exact level $N$.
By Theorem~\ref{thm:dictionary} and Lemma~\ref{lem:factor-levels}\,\eqref{item:prime-level}, Conjecture~\ref{conj:fricke} asserts that for odd $n$ no minimal zero-sum sequence $S_y$ satisfies $y_i=y_{n-i}$ for all $i$ and $x_0=x_n\ne0$, where $x=A_N^{-1}y$.

\begin{theorem}\label{thm:fricke-family}
Let $n\ge1$ be odd.
There exists a primitive globally irreducible holomorphic eta quotient of level $2^n$ which is a Fricke eigenform if and only if $n\ge9$.
For every odd $n\ge9$ there is a cuspidal example. This disproves Conjecture~\ref{conj:fricke}.
\end{theorem}

\begin{proof}
Let $n=2m+1$.
We first prove reducibility for $0\le m\le3$.
For $m=0$ a nonconstant holomorphic eta quotient with equal exponents is a positive power of $\eta_1\eta_2$, hence reducible.
Suppose $1\le m\le3$ and let $f_x\in H_N$ satisfy $x_j=x_{n-j}$ for all $j$ and $x_0\ne0$.
We shall decompose $x$ into a vector $z$ and its reversal.
Let
\[
 F_i=\sum_{j=0}^n 2^{-|i-j|}x_j,\qquad
 a_i=\sum_{j=0}^m 2^{-|i-j|}x_j,\qquad
 z=\sum_{j=0}^m x_j e_j+\lfloor a_m\rfloor(e_m-e_{m+1}).
\]
Since $y_i=2^{\max(i,n-i)}F_i$, holomorphy implies $F_i\ge0$.
For $i\le m$ the contribution of the indices $j>m$ to $F_i$ is $2^{i-m-1}a_m$ by $x_j=x_{n-j}$.
Hence $F_i=a_i+2^{i-m-1}a_m$, and in particular $2F_m=3a_m\ge0$.
With $\{\,\cdot\,\}$ denoting the fractional part, we obtain from the definition of $z$
\[
 \sum_{j=0}^n 2^{-|i-j|}z_j=
 \begin{cases}
 F_i-2^{i-m-1}\{a_m\},&i\le m,\\
 2^{m-i}\{a_m\},&i>m.
 \end{cases}
\]
For $i<m$ we have $|i-j|\le\max(i,m-i)\le m+1-i$ for $0\le j\le m$, since $m\le3$.
Thus $2^{m+1-i}a_i$ is integral and the nonnegative number $2^{m+1-i}F_i=2^{m+1-i}a_i+a_m$ is at least $\{a_m\}$.
For $i=m$ we have $2F_m=3a_m\ge\{a_m\}$.
It follows that $A_Nz\ge0$.
Reversal interchanges the two halves of $x$ and sends $e_m-e_{m+1}$ to its negative.
Thus $x-z$ is the reversal of $z$, and $A_N(x-z)\ge0$.
Since $z_0=x_0\ne0$, both $z$ and $x-z$ are nonzero.
Hence $S_y$ is not minimal and $f_x=f_zf_{x-z}$ is reducible by Theorem~\ref{thm:dictionary}.

For $m\ge4$ we construct a symmetric zero-sum sequence $S_y$ with $y_{m-1}=y_{m+2}=3$.
For $c\in L_N$ let $s=c_n$ and $b=c_0$.
Since $n$ is odd and $2^i\equiv(-1)^i\bmod3$, Proposition~\ref{prop:endpoint-test} yields $s+b\equiv0\bmod3$ and
\begin{equation}\label{eq:fricke-residue}
 c_i\equiv b+\big(2^{n-2i}-(-1)^i2^{n-i}\big)s
               \pmod{3\cdot2^{n-i}}\qquad (1\le i\le m).
\end{equation}
The congruence for $c_{n-i}$ follows from \eqref{eq:fricke-residue} by interchanging $s$ and $b$.

For $v\in\Z$ and $d\in\N$ let $[v]_d$ denote the residue of $v$ modulo $d$ in $[0,d-1]$.
Let $h=2^{m+2}$ and let $a$ be the unique integer with $1\le a<h$ and $9a\equiv1\pmod h$.
For $s=b=3a$ the last summand $-(-1)^i2^{n-i}s$ in \eqref{eq:fricke-residue} is divisible by $3\cdot2^{n-i}$.
Thus by Proposition~\ref{prop:endpoint-test} there is a vector $y\in L_N$ with
\[
 y_0=y_n=3a,\qquad
 y_i=y_{n-i}=[(1+2^{n-2i})3a]_{3\cdot2^{n-i}}\quad(1\le i\le m).
\]
Since $a$ is odd, all entries of $y$ are odd and hence positive.
By Theorem~\ref{thm:eta-smith} each interior multiplicity is less than the order of its class, and $y_0=y_n=3a<3\cdot2^{n-1}$ since $a<h<2^{n-1}$.
In particular $y_{m-1}=y_{m+2}=[27a]_{3h}=3$ by $9a\equiv1\bmod h$.
Moreover, $y_1-y_0\equiv3\cdot2^{n-2}\bmod{3\cdot2^{n-1}}$ since $a$ is odd.
Both $y_0$ and $y_1$ lie strictly between $0$ and $3\cdot2^{n-1}$, so $y_1-y_0=\pm3\cdot2^{n-2}$.
The inverse formula for $x=A_N^{-1}y$ yields $x_0=x_n=(y_0-y_1)/(3\cdot2^{n-2})=\pm1$.
Hence $f_x$ is a primitive cuspidal Fricke eigenform of exact level $2^n$.

We prove minimality by projecting onto a quotient of $G_N$.
Let $U\mid S_y$ consist of all terms at the six indices $0,n,m-2,m-1,m,m+2$ and let $V=S_yU^{-1}$.
Let $\pi:G_N\to G_N/\langle\supp(V)\rangle$ be the natural homomorphism.
The sequence $V$ is zero-sum free.
Indeed, a zero-sum subsequence of $V$ has both endpoint multiplicities zero.
By \eqref{eq:fricke-residue} and reflection, the multiplicity at each interior index is divisible by the order of its class, hence zero.
Since $\sigma(S_y)=0$ and $\pi$ vanishes on $\supp(V)$, we have $\sigma(\pi(U))=0$.
If $\pi(U)$ is minimal, then any zero-sum subsequence of $S_y$ contains either none or all of $U$.
In the first case the subsequence divides $V$ and is empty, and in the second its complement divides $V$ and is empty.

Let $T\mid U$ with $\sigma(\pi(T))=0$.
We show that $T=1$ or $T=U$.
Then $-\sigma(T)\in\langle\supp(V)\rangle$ is an integral linear combination of the classes at the indices of $V$.
The integers in this combination together with the six multiplicities of $T$ form a vector $c\in L_N$.
We require $0\le c_i\le y_i$ only at the six indices of $U$.
Let $s=c_n$, $b=c_0$, $r=c_{m-1}$ and $t=c_{m+2}$.
By \eqref{eq:fricke-residue} and reflection we obtain
\[
 r\equiv 8s+b,\qquad t\equiv s+8b\pmod h,\qquad
 r\equiv b,\qquad t\equiv s\pmod3,
\]
since $3\mid 8-(-1)^{m-1}h$.
Hence $r+t\equiv b+s\equiv0\bmod3$ and $0\le r,t\le3$.
If $r=t=0$, the congruences modulo $h$ imply $h\mid63s$ and $h\mid63b$, and those modulo $3$ imply $3\mid s$ and $3\mid b$.
Since $h$ is a power of two, both $s$ and $b$ are divisible by $3h$.
Thus $s=b=0$ by $0\le s,b\le3a<3h$, and the other multiplicities of $T$ vanish by \eqref{eq:fricke-residue} and the bounds $c_i\le y_i<\ord(g_{2^i})$ at the interior indices of $U$.
If $r=t=3$, then $\sigma(\pi(UT^{-1}))=0$, and the case $r=t=0$ applied to $UT^{-1}$ yields $T=U$.

We exclude $r+t=3$ by determining the possible values of $s$ and $b$.
Replacing $T$ by $UT^{-1}$ interchanges $r$ and $t$, so we may assume $r\in\{0,1\}$.
Adding the congruences modulo $h$ yields $9(s+b)\equiv3\bmod h$.
Since $9a\equiv1\bmod h$ and $3\mid s+b$, it follows that $s+b\equiv3a\bmod{3h}$.
Now $0\le s+b\le6a<3a+3h$ and $3a<3h$, whence $s+b=3a$.
Substituting $b=3a-s$ yields $7s\equiv r-3a\bmod h$, and $s\equiv3-r\bmod3$.
Consequently
\[
 9a=kh+1,\quad k=[-h^{-1}]_9,\qquad
 s=\frac{uh+3r-1}{21},\quad u=[(1-24r)h^{-1}]_{63}.
\]
Indeed, $9a\equiv1\bmod h$ and $1\le a<h$ determine $k$.
Also $21s\equiv3r-1\bmod h$ and $21s\equiv21(3-r)\bmod63$, so $uh\equiv1-24r\bmod63$.
For $r\in\{0,1\}$ we have $1\le u\le62$, and the formula for $s$ yields the unique solution in $[0,3h)$.

In each case the table specifies an index $j$ of $U$ for which $c_j>y_j$.
Let $m_0\in\{4,\ldots,9\}$ satisfy $m_0\equiv m\bmod6$.
Since $2^6\equiv1\bmod63$, the values of $k$ and $u$ depend only on $m_0$ and $r$.
For $j=n$ we use $c_n=s$.
For $j=m,m-2$ the integer $w$ in the table reduces \eqref{eq:fricke-residue} to the interval $[0,3\cdot2^{n-j})$, so
\[
 c_j=(2^{n-2j}-1)s+3a-2^{n-j}\big((-1)^m(3-r)+3w\big).
\]
\[
\begin{array}{|c|c|c|c|c|c|}\hline
m_0&k&\multicolumn{2}{c|}{r=0}&\multicolumn{2}{c|}{r=1}\\\hline
&& (u,j,w)&c_j-y_j&(u,j,w)&c_j-y_j\\\hline
4&8&(1,m,0)&5(h-1)/7&(40,m,2)&(h-8)/14\\\hline
5&4&(32,n,-)&(4h-8)/21&(20,m-2,5)&(20h-54)/7\\\hline
6&2&(16,n,-)&(2h-8)/21&(10,m-2,1)&(10h-54)/7\\\hline
7&1&(8,n,-)&(h-8)/21&(5,m-2,1)&(5h-54)/7\\\hline
8&5&(4,m-2,0)&(4h-85)/7&(34,m,1)&(2h-4)/7\\\hline
9&7&(2,m-2,1)&(2h-85)/7&(17,m,2)&(h-4)/7\\\hline
\end{array}
\]
The two interior multiplicities in the table are $y_m=[9a]_{3h/2}=[2k]_3h/2+1$ and $y_{m-2}=[99a]_{6h}=[11k]_6h+11$.
Substitution of $s$ and $3a=(kh+1)/3$ yields the displayed differences.
For example, in the first row with $r=1$, $c_m=(4h+3)/7$ and $y_m=h/2+1$.
In each interior entry $y_j$ plus the indicated difference is less than $3\cdot2^{n-j}$, and all differences are positive for $h\ge2^{m_0+2}$.
Thus $c_j>y_j$ for some index $j$ of $U$, contrary to $T\mid U$.
This proves the minimality of $\pi(U)$ and hence of $S_y$.
Thus $f_x$ is an atom of $H_N$ by Theorem~\ref{thm:dictionary} and is globally irreducible by Lemma~\ref{lem:factor-levels}\,\eqref{item:prime-level} since $\lev(f_x)=2^n$.
\end{proof}

\begin{remark}\label{prop:fricke512}
For $n=9$ the construction in Theorem~\ref{thm:fricke-family} yields a form of weight two with $x=(-1,2,2,-2,1,1,-2,2,2,-1)^{\mathsf T}$ and $y=(171,555,267,3,33,33,3,267,555,171)^{\mathsf T}$.
In this case we can prove minimality of $S_y$ with only the three labels at indices $3,4,6$.
For $c\in L_{512}$ let $s=c_9$ and $b=c_0$.
By \eqref{eq:fricke-residue} and reflection we have $c_3\equiv72s+b$, $c_6\equiv s+72b\bmod192$ and $c_4\equiv-30s+b\bmod96$.
Since $192\mid72^2$, it follows that $s\equiv c_6-72c_3$ and $b\equiv c_3-72c_6\bmod192$.
Substituting these residues in $s+b\equiv0\bmod3$ and $c_4\equiv-30s+b\bmod96$, we obtain $c_3+c_6\equiv0\pmod3$ and $c_4-49c_3+6c_6\equiv0\pmod{96}$.
Thus the following homomorphism is well defined.
\[
 G_{512}\longrightarrow C_3\oplus C_{96},\qquad
 [c]\longmapsto(c_3+c_6,c_4-49c_3+6c_6).
\]
We reduce the first entry modulo $3$ and the second modulo $96$.
The subsequence of $S_y$ at indices $3,4,6$ has multiplicities $y_3=3$, $y_4=33$ and $y_6=3$.
Its projection is a minimal zero-sum sequence of length $39$.
For a zero-sum subsequence of this projected sequence, the three multiplicities satisfy $c_3+c_6\in\{0,3,6\}$ and $c_4\equiv49c_3-6c_6\pmod{96}$.
If $c_3+c_6=3$, then $[49c_3-6c_6]_{96}\in\{78,37,92,51\}$, contrary to $0\le c_4\le33$.
For $c_3+c_6=0$ we obtain $c_4=0$, and for $c_3+c_6=6$ we obtain $c_4=33$.
For any zero-sum subsequence of the complement, $c_3=c_6=0$ forces $192\mid s,b$ with $0\le s,b\le171$.
Thus $s=b=0$, and all interior multiplicities vanish by \eqref{eq:fricke-residue} and reflection.
Since the complement maps to zero and is zero-sum free, $S_y$ is minimal zero-sum.
\end{remark}

For $N=p^3$ we can separate the two endpoint exponents without assuming symmetry.
The resulting zero-sum subsequences correspond to $g(z)$ and $h(pz)$ with $g,h\in H_{p^2}$, and either subsequence may be empty.

\begin{theorem}\label{thm:split}
Let $p$ be prime and let $f_x\in H_{p^3}$.
Then $f_x(z)=g(z)h(pz)$ for some $g,h\in H_{p^2}$.
If $x_0x_3\ne0$, both $g$ and $h$ are nonconstant.
In particular, no primitive irreducible holomorphic eta quotient has exact level $p^3$, proving Conjecture~\ref{conj:cube}.
\end{theorem}
\begin{proof}
We first characterize membership in $L_{p^3}$.
For $y\in\Z^4$ let $K=p^2-1$, $\alpha=(y_0-y_1)/(pK)$, $\delta=(y_3-y_2)/(pK)$, $l=\min(y_0,y_1)$ and $r=\min(y_2,y_3)$.
By Theorem~\ref{thm:eta-smith}, $x=A_{p^3}^{-1}y$ satisfies
\[
 x_0=\alpha,\qquad x_3=\delta,\qquad
 x_1=\frac{py_1-y_2-K\alpha}{pK},\qquad
 x_2=\frac{py_2-y_1-K\delta}{pK}.
\]
Suppose $\alpha,\delta\in\Z$.
Then $y_1\equiv l$ and $y_2\equiv r\bmod pK$.
Reducing the numerators of $x_1$ and $x_2$ modulo $K$ and modulo $p$, we obtain $x_1,x_2\in\Z$ if and only if
\begin{equation}\label{eq:cube}
 l\equiv pr\pmod K,\qquad r\equiv\alpha\pmod p,\qquad l\equiv\delta\pmod p .
\end{equation}
Indeed, modulo $K$ the conditions $pl\equiv r$ and $l\equiv pr$ are equivalent since $p^2\equiv1\bmod K$.
Modulo $p$ the two numerators are congruent to $\alpha-r$ and $\delta-l$, since $K\equiv-1\bmod p$.
Thus $y\in L_{p^3}$ if and only if $\alpha,\delta\in\Z$ and \eqref{eq:cube} holds, since $\gcd(p,K)=1$.
For the eta quotient $f_x$ in the theorem we have $y=A_{p^3}x\ge0$, so $l,r\ge0$.

The congruence $l\equiv pr\pmod K$ yields a representation of $(l,r)$ by four pairs.
There exist $u,v,w,t\in\N_0$ such that
\[
 (l,r)=u(K,0)+v(0,K)+w(p,1)+t(1,p).
\]
Indeed, let $w+pt=[r]_K$ with $0\le w,t\le p-1$.
The two digits cannot both be $p-1$, so $0\le pw+t<K$ and $pw+t=[l]_K$.
Thus $u=(l-pw-t)/K$ and $v=(r-w-pt)/K$ are nonnegative integers.
Since $K\equiv-1\bmod p$, the two congruences modulo $p$ in \eqref{eq:cube} become
\[
                 w-v-\alpha\equiv0,\qquad t-u-\delta\equiv0\pmod p.
\]
We separate the endpoint exponents using two independent zero-sum conditions.
Let $e'_1,e'_2$ be independent generators of $C_p\oplus C_p$.
For $j\in\Z$ let $j^+=\max\{j,0\}$.
The sequence
\[
 \underbrace{(e'_1)^{[w+(-\alpha)^+]}(-e'_1)^{[v+\alpha^+]}}_{S_1}\,
 \underbrace{(e'_2)^{[t+(-\delta)^+]}(-e'_2)^{[u+\delta^+]}}_{S_2}
\]
has sum $\sigma(S_1S_2)=(w-v-\alpha)e'_1+(t-u-\delta)e'_2=0$.
Since $\langle e'_1\rangle\cap\langle e'_2\rangle=\{0\}$, we have $\sigma(S_1)=\sigma(S_2)=0$.

We construct a zero-sum subsequence $S_c\mid S_y$ corresponding to the endpoint exponents $\alpha,0$.
Let
\[
 c=\big(pK\alpha^++pw,\ pK(-\alpha)^++pw,\ Kv+w,\ Kv+w\big)^{\mathsf T}.
\]
By the definitions of $\alpha,\delta,l,r$, we have $y_0=l+pK\alpha^+$, $y_1=l+pK(-\alpha)^+$, $y_2=r+pK(-\delta)^+$ and $y_3=r+pK\delta^+$.
Since $l=Ku+pw+t$ and $r=Kv+w+pt$, it follows that $0\le c\le y$.
For $c$ the endpoint exponents are $\alpha$ and $0$, with $\min(c_0,c_1)=pw$ and $\min(c_2,c_3)=Kv+w$.
Then $pw\equiv p(Kv+w)\bmod K$ and $Kv+w\equiv w-v\equiv\alpha\bmod p$ by $\sigma(S_1)=0$.
Thus $c$ satisfies \eqref{eq:cube}.
For $y-c$ the endpoint exponents are $0,\delta$ and the minima are $Ku+t,pt$.
Now $Ku+t\equiv p^2t\bmod K$ and $Ku+t\equiv t-u\equiv\delta\bmod p$ by $\sigma(S_2)=0$.
Hence $y-c$ also satisfies \eqref{eq:cube}.

By Theorem~\ref{thm:dictionary}, $S_c$ and $S_{y-c}$ correspond to two factors of $f_x$.
The first factor $g$ belongs to $H_{p^2}$ since its exponent at $p^3$ is zero.
The second has exponent zero at $1$, so it has the form $h(pz)$ with $h\in H_{p^2}$ by the rescaling criterion following \eqref{eq:cusp}.
If $x_0x_3\ne0$, then $\alpha\delta\ne0$, and both factors are nonconstant.
Primitivity implies $x_0\ne0$, and exact level $p^3$ implies $x_3\ne0$.
\end{proof}

The atoms of $H_{p^3}$ are precisely the atoms of $H_{p^2}$ and their rescalings by $p$.
Indeed, for an atom $f_x$ of $H_{p^3}$ we have $g=1$ or $h=1$ in Theorem~\ref{thm:split}.
The nonconstant factor among $g,h$ is an atom of $H_{p^2}$, since any nontrivial decomposition there would yield one of $f_x$, after rescaling by $p$ if $g=1$.
Conversely, every atom of $H_{p^2}$ is irreducible by Lemma~\ref{lem:factor-levels}\,\eqref{item:prime-level} at its exact level, or by weight at level one.
The Fricke involution $W_{p^3}$ interchanges the conditions $x_3=0$ and $x_0=0$ and hence maps $H_{p^2}$ onto $\{h(pz):h\in H_{p^2}\}$.
Since reversal of the exponent column commutes with $A_{p^3}$, $W_{p^3}$ is an automorphism of $H_{p^3}$ and preserves atoms.

\section{Zero-sum sequences at coprime levels}\label{sec:tensor}

Throughout this section let $\gcd(M,N)=1$ and let $x$ and $y$ be the exponent columns of $f_x\in H_M$ and $f_y\in H_N$.
Let $A=A_M$, $B=A_N$, $u=Ax$ and $v=By$.
Each divisor of $MN$ has a unique expression $d\delta$ with $d\mid M$ and $\delta\mid N$.
We arrange exponent and multiplicity vectors at level $MN$ as matrices, with entry $(d,\delta)$ corresponding to the divisor $d\delta$.
By \eqref{eq:cusp}, the product
\[
 f_x\circledast f_y=\prod_{d\mid M}\prod_{\delta\mid N}\eta_{d\delta}^{x_dy_\delta}
 \quad\text{has multiplicity matrix}\quad
 Axy^{\mathsf T}B^{\mathsf T}=uv^{\mathsf T}.
\]
The product $\circledast$ is commutative and associative on forms of pairwise coprime levels, with $\eta_1\circledast f=f$.
Since multiplication adds exponent columns, $(F_1F_2)\circledast f_y=(F_1\circledast f_y)(F_2\circledast f_y)$ for $F_1,F_2\in H_M$.

Conjecture~\ref{conj:tensor} asserts that $f_x\circledast f_y$ is globally irreducible whenever $f_x$ and $f_y$ are globally irreducible.
By Theorem~\ref{thm:dictionary}, $f_x\circledast f_y$ is globally irreducible if and only if the corresponding sequence is minimal zero-sum at every multiple of $MN$.
For each such multiple we extend the exponent vector by zeros and compute the cusp multiplicities by \eqref{eq:cusp}.

For an integral matrix $W=(W_{ij})_{i\mid M,\,j\mid N}$ let $[W]$ be the class of the corresponding vector in $G_{MN}$.
For $W\ge0$ let $S_W$ be the sequence in which the label $(i,j)$ has multiplicity $W_{ij}$.
Then $\sigma(S_W)=[W]=0$ if and only if $A^{-1}WB^{-\mathsf T}$ is integral, where $B^{-\mathsf T}=(B^{-1})^{\mathsf T}$.
For $i\mid M$ let $g_i=e_i+L_M\in G_M$.

\begin{theorem}\label{thm:row-test}
The map from $G_{MN}$ to $G_N^{\tau(M)}$ sending $[W]$ to the classes of the rows of $W$ is part of the exact sequence
\[
 0\longrightarrow G_M^{\tau(N)}\longrightarrow G_{MN}
 \longrightarrow G_N^{\tau(M)}\longrightarrow 0 .
\]
Suppose $S_W$ is nonempty and zero-sum.
Each row of $W$ then represents a zero-sum sequence at level $N$.
Suppose that each row is partitioned into minimal zero-sum subsequences.
These partitions determine a sequence $T$ over $G_M^{\tau(N)}$.
Each part of row $i$ with multiplicity column $c$ contributes the element $z g_i=(z_jg_i)_{j\mid N}$, where $z=B^{-1}c$ is its exponent column.
Then $\sigma(T)=0$ and
\[
 \max\mathsf L_{MN}(S_W)=\max_T\max\mathsf L(T),
\]
where the maximum on the right is over all choices of the row partitions.
In particular, $S_W$ is minimal zero-sum if and only if every such $T$ is minimal zero-sum.
\end{theorem}
\begin{proof}
We first identify the kernel of the row map.
By \eqref{eq:cusp}, $L_{MN}$ consists of the matrices $ARB^{\mathsf T}$ with $R$ integral.
Every row of such a matrix belongs to $L_N$, so the row map is well defined, and it is onto since the rows can be prescribed independently.
The class $[W]$ belongs to the kernel precisely when $W=ZB^{\mathsf T}$ with $Z$ integral.
Now $[Z_1B^{\mathsf T}]=[Z_2B^{\mathsf T}]$ if and only if $Z_1-Z_2=AR$ for some integral $R$, that is, every column of $Z_1-Z_2$ belongs to $L_M$.
Thus the map sending the tuple of column classes of $Z$ to $[ZB^{\mathsf T}]$ identifies $G_M^{\tau(N)}$ with the kernel.

We show that $\max\mathsf L(T)\le\max\mathsf L_{MN}(S_W)$ for every row partition.
Let $Z=WB^{-\mathsf T}$.
The exponent columns of the parts of row $i$ sum to the transpose of row $i$ of $Z$.
Hence $\sigma(T)$ is the tuple of column classes of $Z$, which is zero since $[W]=0$.
If $T'\mid T$ and $\sigma(T')=0$, the corresponding parts of the rows of $W$ form a matrix $W'$ with $[W']=0$ by the same identification of the kernel.
Thus a partition of $T$ into $k$ minimal zero-sum subsequences yields a partition of $S_W$ into $k$ nonempty zero-sum subsequences.
Splitting these further if necessary, we obtain at least $k$ minimal zero-sum subsequences.

For the reverse inequality, let $S_W=S_{W_1}\cdot\ldots\cdot S_{W_k}$ be a factorization with $k=\max\mathsf L_{MN}(S_W)$.
Since $[W_j]=0$ for $1\le j\le k$, each row of $W_j$ represents a zero-sum sequence at level $N$.
We partition each of these rows into minimal zero-sum subsequences and combine the partitions in row $i$ of $W_1,\ldots,W_k$ to obtain a partition of row $i$ of $W$.
In the resulting $T$, the parts from $W_j$ form a nonempty zero-sum subsequence by exactness.
These $k$ subsequences partition $T$, whence $\max\mathsf L(T)\ge k$.
\end{proof}

A single choice of the row partitions need not detect a proper zero-sum subsequence of $S_W$.
For $M=3$, $N=2$ and $f=\eta_2^2$, the rows of the multiplicity matrix of $f$ are $(6,12)$ and $(2,4)$.
Consider the partitions
\[
 (6,12)=3(0,3)+3(2,1),\qquad (2,4)=2(1,2).
\]
Both labels at level $2$ represent the same class of order three, so each part is minimal zero-sum.
The parts $(0,3),(2,1),(1,2)$ have exponent columns $(-1,2)^{\mathsf T},(1,0)^{\mathsf T},(0,1)^{\mathsf T}$ in that order.
For $g=g_1\in G_3$ we have $\ord(g)=8$ and $g_3=-3g$ by Remark~\ref{rem:example}, so
\[
 T=(-g,2g)^{[3]}(g,0)^{[3]}(0,-3g)^{[2]}.
\]
We show that $T$ is minimal zero-sum.
In any zero-sum subsequence of $T$, the multiplicities of $(-g,2g)$ and $(g,0)$ are equal since their difference is divisible by $8$ and has absolute value at most $3$.
Let $r$ be their common multiplicity and $s$ that of $(0,-3g)$.
Then $8\mid 2r-3s$ and $-6\le 2r-3s\le 6$, whence $(r,s)\in\{(0,0),(3,2)\}$.
On the other hand, $f=\eta_2\cdot\eta_2$ in $H_6$.
If we partition the rows $(3,6)$ and $(1,2)$ of $\eta_2$ and repeat each partition twice, the parts from one factor $\eta_2$ form a nonempty proper zero-sum subsequence of the resulting $T$.

We call an indexed family $(g_i)_{i\in I}$ independent if every relation $\sum_{i\in I}a_i g_i=0$ with $a_i\in\Z$ satisfies $\ord(g_i)\mid a_i$ for all $i\in I$.
Otherwise the family is dependent.
Row $i$ of $uv^{\mathsf T}$ has transpose $u_i v=B(u_i y)$ and corresponds to $f_y^{u_i}$.
When $S_u$ and $S_v$ are minimal zero-sum, a nonempty proper zero-sum subsequence of $S_{uv^{\mathsf T}}$ forces a dependence among the $g_i$ for which $f_y^{u_i}$ has more than one factorization.

\begin{proposition}\label{prop:row-obstruction}
Suppose $S_u$ and $S_v$ are minimal zero-sum sequences.
If $S_W$ is a nonempty proper zero-sum subsequence of $S_{uv^{\mathsf T}}$, then $\operatorname{rank}W\ge2$ and the indexed family
\[
 \bigl(g_i:\ f_y^{u_i}\text{ has at least two distinct factorizations in }H_N\bigr)
\]
is dependent.
The same assertion holds with $(M,x,u)$ and $(N,y,v)$ interchanged and $W$ replaced by $W^{\mathsf T}$.
\end{proposition}
\begin{proof}
We first prove that $\operatorname{rank}W\ge2$.
Since $S_W$ is nonempty, $W\ne0$.
Assume to the contrary that $W$ has rank one.
Then $A^{-1}WB^{-\mathsf T}$ is an integral matrix of rank one.
Dividing a nonzero column by the gcd of its entries, we obtain a primitive integral column.
By B\'ezout's identity, every integral column in its rational span is an integral multiple of it.
Hence $W=ab^{\mathsf T}$ with $a\in L_M$ and $b\in L_N$.
Since $W\ge0$, we may assume $a,b\ge0$ after changing both signs if necessary.
The inequality $ab^{\mathsf T}\le uv^{\mathsf T}$ implies $a_i=0$ whenever $u_i=0$ and $b_j=0$ whenever $v_j=0$.
We have $\max_{u_i>0}a_i/u_i\ge1$, since otherwise $S_a$ would be a nonempty proper zero-sum subsequence of $S_u$.
Likewise $\max_{v_j>0}b_j/v_j\ge1$.
The product of the two maxima is at most one since $a_i b_j\le u_i v_j$ for all $i,j$.
Thus $0\ne a\le u$ and $0\ne b\le v$, so minimality implies $a=u$ and $b=v$.
Hence $S_W=S_{uv^{\mathsf T}}$, a contradiction.

We next prove that $(g_i)_{i\in I}$ is dependent for $I=\{i\in\mathcal D_M:|\mathsf Z_N(f_y^{u_i})|\ge2\}$.
Assume to the contrary that $(g_i)_{i\in I}$ is independent.
For $i\mid M$ let $m_i=\ord(g_i)$.
Since $\operatorname{rank}W\ge2$ and $W\le uv^{\mathsf T}$, at least two entries of $u$ are positive.
If $u_i\ge m_i$, then $g_i^{[m_i]}$ is a nonempty proper zero-sum subsequence of $S_u$, contrary to minimality.
Thus $u_i<m_i$ for every $i$.
Let $z_i^{\mathsf T}$ be row $i$ of $Z=WB^{-\mathsf T}$.
For $i\notin I$, row $i$ of $W$ and the complementary row of $uv^{\mathsf T}-W$ yield the decomposition $f_y^{u_i}=f_{z_i}f_{u_iy-z_i}$ in $H_N$.
The unique factorization of $f_y^{u_i}$ consists of $u_i$ factors equal to $f_y$, so $f_{z_i}$ is a power of $f_y$ and $z_i\in\Z y$.

We determine the residues of the rows of $Z$ modulo the orders $m_i$.
A common divisor $d>1$ of the entries of $y$ would yield $v/d=B(y/d)\in L_N$, contrary to the minimality of $S_v$.
Thus by B\'ezout's identity there exists an integral column $b$ with $y^{\mathsf T}b=1$.
Since $\sigma(S_W)=0$, we have $Z=AR$ with $R$ integral.
Hence $k=Zb\in L_M$ and each column of $Z-ky^{\mathsf T}$ belongs to $L_M$.
For $i\notin I$ we have $z_i\in\Z y$, so $y^{\mathsf T}b=1$ implies $z_i=(z_i^{\mathsf T}b)y=k_i y$.
Thus every column of $Z-ky^{\mathsf T}$ is a relation supported on $I$.
By independence, $z_i-k_i y\in m_i\Z^{\tau(N)}$ for every $i$.
Since $m_i e_i\in L_M$, reducing each $k_i$ modulo $m_i$ preserves $k\in L_M$ and $z_i\equiv k_i y\pmod{m_i}$.

We show that the resulting vector $k$ with $0\le k_i<m_i$ satisfies $k\le u$.
If $u_i<k_i<m_i$ for some $i$, then $0\le Bz_i\le u_i v$ implies
\[
 0\le (k_i-u_i)v/m_i\le (k_iv-Bz_i)/m_i\le k_i v/m_i\le v .
\]
The congruence $z_i\equiv k_i y\pmod{m_i}$ implies $(k_iv-Bz_i)/m_i\in L_N$.
Since $0<k_i-u_i$ and $k_i<m_i$, this vector differs from both $0$ and $v$, contrary to the minimality of $S_v$.
Thus $0\le k\le u$, and the minimality of $S_u$ implies $k=0$ or $k=u$.
If $k=0$, then $Bz_i/m_i\in L_N$ and $0\le Bz_i/m_i\le (u_i/m_i)v$.
Since $u_i<m_i$, the minimality of $S_v$ implies $Bz_i=0$ for every $i$, so $W=0$.
If $k=u$, then $u_i y-z_i\in m_i\Z^{\tau(N)}$, and the same argument for the rows of $uv^{\mathsf T}-W$ yields $W=uv^{\mathsf T}$.
Both conclusions contradict the hypothesis on $S_W$.
Applying the result to $W^{\mathsf T}$ proves the assertion for $f_x^{v_j}$.
\end{proof}

\begin{corollary}\label{cor:boundary}
Let $M=p^n$ with $p$ prime and $n\ge3$.
In this corollary and its proof $g_i$ denotes the class at the label $p^i$ for $0\le i\le n$.
An indexed subfamily of $(g_i)_{i=0}^n$ is dependent if and only if its index set contains $\{0,1\}$ or $\{n-1,n\}$.
Consequently, if $S_u,S_v$ are minimal zero-sum and $S_{uv^{\mathsf T}}$ has a nonempty proper zero-sum subsequence, then at least one of the two powers
\[
             f_y^{\min(u_0,u_1)},\qquad f_y^{\min(u_{n-1},u_n)}
\]
has two distinct factorizations in $H_N$. In particular, if $\min(u_0,u_1)\le1$ and $\min(u_{n-1},u_n)\le1$, then $S_{uv^{\mathsf T}}$ is minimal zero-sum whenever $S_u$ and $S_v$ are minimal zero-sum.
\end{corollary}
\begin{proof}
We first show that a dependent family of labels at $p^n$ contains both $0,1$ or both $n-1,n$. Suppose that a family contains neither pair, and let $c\in L_M$ be a relation supported on this family. With $b=c_0$, $s=c_n$ and $K=p^2-1$, Proposition~\ref{prop:endpoint-test} and reflection yield
\[
 c_1\equiv b-Kp^{n-2}s,\qquad
 c_{n-1}\equiv s-Kp^{n-2}b\pmod{Kp^{n-1}} .
\]
Since $b=0$ or $c_1=0$, the first congruence implies $Kp^{n-2}\mid b$.
Similarly, $s=0$ or $c_{n-1}=0$, so $Kp^{n-2}\mid s$.
Now $n\ge3$ implies $p\mid b$ and $p\mid s$.
The congruences therefore reduce to $c_1\equiv b$ and $c_{n-1}\equiv s\pmod{Kp^{n-1}}$.
One entry in each pair is zero, whence $Kp^{n-1}\mid b$ and $Kp^{n-1}\mid s$.
Since $\ord(g_0)=\ord(g_n)=Kp^{n-1}$, we have $c-be_0-se_n\in L_M$.
By \eqref{eq:ends}, $\ord(g_i)\mid c_i$ for $1\le i\le n-1$, proving independence.

Conversely, $\ord(g_0)=\ord(g_1)=Kp^{n-1}$.
By Theorem~\ref{thm:eta-smith}, $b_{1,M}+b_{p,M}=p(pe_1-e_2)$.
Thus $A_M(pe_1-e_2)=Kp^{n-2}(e_0+e_1)$, whence $g_0,g_1$ are dependent.
Reflection yields $Kp^{n-2}(e_{n-1}+e_n)\in L_M$ and proves the dependence of $g_{n-1},g_n$.

If $S_{uv^{\mathsf T}}$ has a nonempty proper zero-sum subsequence, then by Proposition~\ref{prop:row-obstruction} the set $\{i:|\mathsf Z_N(f_y^{u_i})|\ge2\}$ contains $\{0,1\}$ or $\{n-1,n\}$.
The smaller exponent in the pair so obtained is at least two, since $1$ and $f_y$ have unique factorizations in $H_N$.
\end{proof}

For $MN=3^6\cdot5^4=455625$ we construct a nonempty proper zero-sum subsequence of $S_{uv^{\mathsf T}}$ from two disjoint subsequences whose sums are opposite elements of order $24$.

\begin{theorem}\label{thm:counter}
There exist primitive, globally irreducible, cuspidal Fricke eigenforms of coprime exact levels $M$ and $N$ whose product under $\circledast$ factors nontrivially in $H_{MN}$.
This disproves Conjecture~\ref{conj:tensor}.
\end{theorem}
\begin{proof}
Let $M=3^6$, $N=5^4$, with indices in increasing order of the prime powers. By \eqref{eq:cusp} the following exponent columns have the indicated multiplicities.
\[
\begin{aligned}
 x^{\mathsf T}&=(-1,6,-2,1,-2,6,-1),& u^{\mathsf T}&=(593,1241,17,25,17,1241,593),\\
 y^{\mathsf T}&=(-1,8,-3,8,-1),& v^{\mathsf T}&=(339,939,3,939,339).
\end{aligned}
\]
Symmetry, nonzero endpoint exponents and strictly positive multiplicities ensure all the stated properties of the inputs except irreducibility.

We first verify that $S_u$ is minimal zero-sum.
Let $0\le c=Az\le u$ with $z$ integral.
Since $c_0-c_1=648z_0\in[-1241,593]$, we have $z_0\in\{-1,0\}$ and likewise for $z_6$ by reflection.
For $l=z_0+3z_1+9z_2$ and $r=z_6+3z_5+9z_4$ we have
\[
 c_3=l+r+27z_3,\qquad c_2-c_3=8l,\qquad c_4-c_3=8r .
\]
Thus $-3\le l,r\le2$ and $0\le c_3\le25$ force $z_3\in\{0,1\}$. Passing to $x-z$ if necessary, suppose $z_3=0$. Now $0\le9l+r,l+9r\le17$. Neither $l$ nor $r$ can be negative since the other is at most two. Once both are nonnegative, neither can equal two. Hence $l,r\in\{0,1\}$. Reduction modulo three forces $l=z_0=r=z_6=0$. Thus $z_1=-3z_2$, $z_5=-3z_4$ and $c_0=-648z_2$, $c_6=-648z_4$. Both multiplicities are at most $593$, so $z=0$.

For $S_v$ we use the two endpoint differences and the middle multiplicity.
Let $0\le c=Bz\le v$ with $z$ integral.
Since $c_0-c_1=600z_0$ and $c_4-c_3=600z_4$ both lie in $[-939,339]$, we have $z_0,z_4\in\{-1,0\}$.
By \eqref{eq:cusp}, $c_2\equiv z_0+z_4\pmod5$.
If $z_0\ne z_4$, then $c_2\equiv-1\pmod5$, contrary to $0\le c_2\le3$.
When $z_0=z_4=-1$, we replace $z$ by $y-z$ and $c$ by $v-c$, since $0\le B(y-z)=v-c\le v$.
We may therefore assume $z_0=z_4=0$, whence $5\mid c_2$ and $c_2=0$.
Now $c_2=5(z_1+5z_2+z_3)=0$, so $c_0=c_0-c_2=120z_1$ and $c_4=c_4-c_2=120z_3$.
Since $0\le z_1,z_3\le2$ and $5\mid z_1+z_3$, we obtain $z_1=z_3=z_2=0$.
Thus the original $c$ is either $0$ or $v$, proving the minimality of $S_v$.
Since $\lev(f_x)=3^6$ and $\lev(f_y)=5^4$, global irreducibility follows from Theorem~\ref{thm:dictionary} and Lemma~\ref{lem:factor-levels}\,\eqref{item:prime-level}.

We next construct two subsequences with opposite sums in $G_{MN}$.
Let
\[
\begin{aligned}
 \alpha^{\mathsf T}&=(1,1,1,1,9,0,81),& \beta^{\mathsf T}&=(0,0,0,0,0,81,0),\\
 s^{\mathsf T}&=(1,0,-2,10,-1),& t^{\mathsf T}&=(-7,48,-10,2,7).
\end{aligned}
\]
By Theorem~\ref{thm:row-test}, the classes of $\alpha(Bs)^{\mathsf T}$ and $\beta(Bt)^{\mathsf T}$ in the kernel correspond to $s[\alpha]$ and $t[\beta]$ in $G_M^5$. Since
\[
 24A^{-1}\alpha=(0,0,0,0,3,-2,3)^{\mathsf T},\qquad
 24A^{-1}\beta=(0,0,0,0,-3,10,-3)^{\mathsf T},
\]
the entries of $24A^{-1}\alpha$ have gcd one and $24A^{-1}\beta\equiv7(24A^{-1}\alpha)\pmod{24}$.
Thus $\ord([\alpha])=24$ and $A^{-1}(\beta-7\alpha)\in\Z^7$, whence $[\beta]=7[\alpha]$.
Let $h=s[\alpha]\in G_M^5$.
Then $\ord(h)=24$ since $s_0=1$.
Moreover, $t+7s=24(0,2,-1,3,0)^{\mathsf T}$ and $7^2\equiv1\pmod{24}$ imply $t[\beta]=7t[\alpha]=-h$.

We verify that the two matrices define disjoint subsequences of $S_{uv^{\mathsf T}}$.
By \eqref{eq:cusp},
\[
 P=Bs=(624,24,0,1176,576)^{\mathsf T},\qquad
 Q=Bt=(1392,5592,0,408,4608)^{\mathsf T}.
\]
Comparing the entries with those of $v$, we obtain $0\le9P<17v$ and $0\le Q<14v$.
For $W=\alpha P^{\mathsf T}+\beta Q^{\mathsf T}$ we have $W^{\mathsf T}=(P,P,P,P,9P,81Q,81P)$.
Since $81Q<81\cdot14v<1241v$ and $81P<9\cdot17v<593v$, we have $0\le W<uv^{\mathsf T}$ entrywise.
The two summands of $W$ have disjoint row supports, and the class $[W]$ in the kernel of the row map corresponds to $h+(-h)=0$ in $G_M^5$.
Thus $S_W$ is a nonempty proper zero-sum subsequence of $S_{uv^{\mathsf T}}$, so $f_x\circledast f_y$ is reducible in $H_{MN}$ by Theorem~\ref{thm:dictionary}.
Since $W$ is a sum of two matrices of rank one and the rows $P^{\mathsf T},81Q^{\mathsf T}$ are linearly independent, $\operatorname{rank}W=2$.
Hence the bound in Proposition~\ref{prop:row-obstruction} is sharp.

The exponent matrix for $S_W$ is $R=A^{-1}WB^{-\mathsf T}$ and that for its complement is $xy^{\mathsf T}-R$.
Substituting $W$, we obtain $R=(A^{-1}\alpha)s^{\mathsf T}+(A^{-1}\beta)t^{\mathsf T}$, whose first four rows are zero and whose last three rows are
\[
 \begin{pmatrix}
  1&-6&1&1&-1\\
 -3&20&-4&0&3\\
  1&-6&1&1&-1
 \end{pmatrix}.
\]
The entries of $R$ sum to $8$, so those of $xy^{\mathsf T}-R$ sum to $7\cdot11-8=69$.
\end{proof}

In this example $f_x^2$ has non-unique factorizations in $H_M$ and $f_y^2$ has non-unique factorizations in $H_N$.
Indeed, $P\le2v$ and $P$ is not a multiple of $v$, while $2u_1=2482$ exceeds the order $1944$ of the class at index $1$.
Thus $S_P\mid S_v^2$ and a pure minimal zero-sum sequence at index $1$ divides $S_u^2$.
Partitioning each of these zero-sum subsequences and its complement into minimal zero-sum sequences yields partitions distinct from $S_v\cdot S_v$ and $S_u\cdot S_u$.

For a globally irreducible $f_y$, a linear combination of the rows with strictly positive weights suffices to prove irreducibility of $f_x\circledast f_y$ when $f_x$ has weight $1/2$ or is an axial generator.
For primitive $f_x$ of weight $1/2$, see \cite[proof of Corollary~1, (4.1)]{B17}.
The proof below follows the contraction argument of \cite[Section~6, Lemma~1]{B17}.

\begin{theorem}\label{thm:tensor}
Suppose $f_y\in H_N$ is globally irreducible.
If $f_x\in H_M$ has weight $1/2$ or $x=b_{i,M}$ for some $i\mid M$, then $f_x\circledast f_y$ is globally irreducible.
In particular, there are exactly $\tau(M)$ globally irreducible axial eta quotients on $\Gamma_0(M)$, proving Conjecture~\ref{conj:axial}.
\end{theorem}
\begin{proof}
We prove minimality at every multiple of $MN$.
Let $M'N'$ be such a multiple, where $M'$ is the product of the full prime powers in $M'N'$ for primes dividing $M$.
Thus $M\mid M'$, $N\mid N'$ and $\gcd(M',N')=1$.
Let $x',y'$ be the extensions of $x,y$ by zeros and let $u'=A_{M'}x'$, $v'=A_{N'}y'$.
For minimality it suffices to find an integral column $h$ with $h^{\mathsf T}x'=1$ and $w^{\mathsf T}=h^{\mathsf T}A_{M'}^{-1}>0$.
Indeed, let $S_W$ be any zero-sum subsequence of $S_{u'(v')^{\mathsf T}}$.
Then $0\le W=A_{M'}R A_{N'}^{\mathsf T}\le u'(v')^{\mathsf T}$ with $R$ integral, so
\[
 0\le W^{\mathsf T}w=A_{N'}R^{\mathsf T}h\le v'
\]
since $w^{\mathsf T}u'=h^{\mathsf T}x'=1$.
Now $W^{\mathsf T}w\in L_{N'}$, and $S_{v'}$ is minimal zero-sum by the global irreducibility of $f_y$.
Thus $W^{\mathsf T}w\in\{0,v'\}$.
Since $w>0$, we have $W=0$ if $W^{\mathsf T}w=0$ and $u'(v')^{\mathsf T}-W=0$ if $W^{\mathsf T}w=v'$.

We construct $h$ as a tensor product over the primes dividing $M$.
For $p^a\Vert M$ and $p^b\Vert M'$, Theorem~\ref{thm:eta-smith} shows that a local column $h$ satisfies $h^{\mathsf T}A_{p^b}^{-1}>0$ if and only if
\[
 ph_0>h_1,\qquad ph_b>h_{b-1},\qquad
 (p^2+1)h_j>p(h_{j-1}+h_{j+1})\quad(0<j<b).
\]
If $f_x$ has weight $1/2$, let every entry of each local column equal $1$.
Indeed, $p>1$ and $p^2+1>2p$, and the entries of $x'$ sum to $2\wt(f_x)=1$.

For an axial generator, the nonzero entries of the local primitive column are consecutive.
On these positions let $h$ have entries $(1,p-1)$ for $(p,-1)$, $(p-1,1)$ for $(-1,p)$ and $(p-1,1,1)$ for $(-p,p^2+1,-p)$.
Extend $h$ to the left by its first prescribed entry and to the right by its last.
The scalar product with the corresponding primitive column extended by zeros is $p-(p-1)=1$ in the first two cases and $-p(p-1)+p^2+1-p=1$ in the third.
The endpoint inequalities follow from $1\le h_j\le p-1$.
For $0<j<b$ with $h_j=1$, we have $h_{j-1}+h_{j+1}\le p$, so $p(h_{j-1}+h_{j+1})\le p^2<p^2+1$.
For $h_j=p-1$, the interior inequality follows from $h_{j-1}+h_{j+1}\le 2(p-1)$ and $p^2+1>2p$.
By Theorem~\ref{thm:eta-smith}, $x'$ and $A_{M'}^{-1}$ are tensor products, so the tensor product of the local columns satisfies $h^{\mathsf T}x'=1$ and $h^{\mathsf T}A_{M'}^{-1}>0$.
For $M=1$ we have $h=(1)$.

Finally, $\eta_1$ has weight $1/2$ and is globally irreducible.
Since $f_{b_{i,M}}\circledast\eta_1=f_{b_{i,M}}$, all $\tau(M)$ axial generators are globally irreducible.
All other axial eta quotients are powers $f_{b_{i,M}}^a$ with $a\ge2$.
\end{proof}

We extend the counterexample in Theorem~\ref{thm:counter} to arbitrarily large weights by taking products under $\circledast$ with cuspidal eta quotients of prime square level.

\begin{corollary}\label{cor:many-tensor}
For every $k\in\N$ there are infinitely many pairs of primitive, globally irreducible, cuspidal Fricke eigenforms $f,g$ of coprime levels such that $\min\{\wt(f),\wt(g)\}>k$ and $f\circledast g$ admits a nontrivial decomposition in $H_{\lev(f)\lev(g)}$.
\end{corollary}
\begin{proof}
We first show that $P_q=\eta_q^{q+1}/(\eta_1\eta_{q^2})$ preserves irreducibility under $\circledast$ at coprime levels for every prime $q$.
Its exponent column $a_q=(-1,q+1,-1)^{\mathsf T}$ satisfies $A_{q^2}a_q=(q-1,q^2+q-2,q-1)^{\mathsf T}$.
For every $b\ge2$, let $a'_q$ be the extension of $a_q$ by zeros to level $q^b$ and let $h=(q-1,1,\ldots,1)^{\mathsf T}\in\Z^{b+1}$.
Then $h^{\mathsf T}a'_q=1$ and $h^{\mathsf T}A_{q^b}^{-1}>0$ by Theorem~\ref{thm:eta-smith}, since $q(q-1)>1$, $q>1$ and $h_{j-1}+h_{j+1}\le q$ for $0<j<b$.
By the proof of Theorem~\ref{thm:tensor}, $P_q\circledast f_y$ is therefore globally irreducible for every globally irreducible $f_y\in H_N$ with $q\nmid N$.

For the counterexamples, let $f_x,f_y$ be the forms in the proof of Theorem~\ref{thm:counter} and let $q,s>\max\{5,2k\}$ be distinct primes.
Then $f_x\circledast P_q$ and $f_y\circledast P_s$ are globally irreducible.
Since the entries of $x$ sum to $7$ and those of $y$ to $11$, we have $\wt(f_x\circledast P_q)=7(q-1)/2>k$ and $\wt(f_y\circledast P_s)=11(s-1)/2>k$.
The exponent columns $x\otimes a_q$ and $y\otimes a_s$ are symmetric and nonzero at both ends, so the forms are primitive Fricke eigenforms of coprime exact levels $3^6q^2$ and $5^4s^2$.
Both forms are cuspidal since their multiplicity vectors are tensor products of positive vectors.
Let $F_1,F_2$ be the two factors of $f_x\circledast f_y$ in the proof of Theorem~\ref{thm:counter}.
Then
\[
 (f_x\circledast P_q)\circledast(f_y\circledast P_s)
   =(F_1\circledast P_q\circledast P_s)(F_2\circledast P_q\circledast P_s).
\]
Indeed, $\circledast$ is associative and commutative at pairwise coprime levels and distributes over multiplication.
By \eqref{eq:cusp}, each factor on the right has a nonzero, nonnegative multiplicity vector and is therefore a nonunit at level $3^6q^2\cdot5^4s^2$.
For each $s$ there are infinitely many possible primes $q$, and distinct $q$ yield distinct exact levels $3^6q^2$.
\end{proof}

For $M=p^n$, the classes $g_{p^i}$ with $0<i<n$ are independent by \eqref{eq:ends}.
This independence allows us to replace strict positivity in the contraction argument by $w_j>0$ at the endpoints and $w_j=0$ for $0<j<n$ at level $p^n$.

\begin{proposition}\label{prop:ends}
Let $M=p^n$ with $p$ prime and $n\ge1$.
Let $f_x$ be an atom of $H_M$ with $u_0,u_n>0$, where $u=A_Mx$.
If
\[
 n\ \text{is even and }u_0=u_n=1
 \qquad\text{or}\qquad
 n\ \text{is odd and }u_0+u_n=p+1,
\]
then $f_x\circledast f_y$ is globally irreducible for every globally irreducible $f_y\in H_N$ with $p\nmid N$.
In particular, $\mathcal H_{p,n}\circledast f_y$ is globally irreducible under these assumptions on $f_y$ and $N$ when $n$ is even.
\end{proposition}
\begin{proof}
We construct an integral column $h$ with $h^{\mathsf T}x=1$ from the endpoint rows of $A_{p^n}$.
Let $r_0=(p^{n-j})_{j=0}^n$, $r_n=(p^j)_{j=0}^n$ and $K=p^2-1$.
Define
\[
 h^{\mathsf T}=
 \begin{cases}
  (r_0+(K-1)r_n)/K,& n\ \text{even},\\
  (r_0+r_n)/(p+1),& n\ \text{odd}.
 \end{cases}
\]
If $n$ is even, then $r_0\equiv r_n\pmod K$ since $p^2\equiv1\pmod K$.
If $n$ is odd, then $r_0+r_n\equiv0\pmod{p+1}$ since $p\equiv-1\pmod{p+1}$.
Thus $h$ is integral, and $r_0x=u_0$, $r_nx=u_n$ imply $h^{\mathsf T}x=1$ by the endpoint conditions.

We determine the indices $j$ for which $w_j>0$ at an arbitrary multiple $p^bN'$ of $p^nN$ with $p\nmid N'$.
Extend $x$ by zeros to $x'$ at level $p^b$ and $y$ to $y'$ at level $N'$.
Let $u'=A_{p^b}x'$ and $v'=A_{N'}y'$.
Let $h_j=h_n$ for $n<j\le b$ and let $w^{\mathsf T}=h^{\mathsf T}A_{p^b}^{-1}$.
For $b=n$, the definition of $h$ yields $w_0,w_n>0$ and $w_j=0$ for $0<j<n$.
For $b>n$, the tridiagonal formula in Theorem~\ref{thm:eta-smith} still yields $w_0>0$ and $w_j=0$ for $0<j<n$, since the entries $h_0,\ldots,h_n$ are unchanged.
For even $n$ we have $K(h_n-h_{n-1})=(p-1)((K-1)p^{n-1}-1)\ge0$, and for odd $n$ we have $(p+1)(h_n-h_{n-1})=(p-1)(p^{n-1}-1)\ge0$.
Hence $w_n>0$ for $b>n$, since
\[
 (p^2+1)h_n-p(h_{n-1}+h_{n+1})\ge(p-1)^2h_n>0 .
\]
For $n<j<b$ we have $(p^2+1)h_j-p(h_{j-1}+h_{j+1})=(p-1)^2h_n>0$, and $ph_b-h_{b-1}=(p-1)h_n>0$ for $b>n$.
Thus $w_j>0$ for $j=0$ or $n\le j\le b$, and $w_j=0$ for $0<j<n$.
Moreover, $w^{\mathsf T}u'=h^{\mathsf T}x'=1$ since $x'_j=0$ for $n<j\le b$.

We prove that $S_{u'(v')^{\mathsf T}}$ is minimal zero-sum.
For a zero-sum subsequence $S_W$ we have $0\le W=A_{p^b}R A_{N'}^{\mathsf T}\le u'(v')^{\mathsf T}$ with $R$ integral.
By global irreducibility of $f_y$, the sequence $S_{v'}$ is minimal zero-sum.
Thus $0\le W^{\mathsf T}w=A_{N'}R^{\mathsf T}h\le v'$ implies $W^{\mathsf T}w\in\{0,v'\}$.
If $W^{\mathsf T}w=v'$, we replace $R$ by $x'(y')^{\mathsf T}-R$ and $W$ by $u'(v')^{\mathsf T}-W$, so that $W^{\mathsf T}w=0$.
Hence only rows $1,\ldots,n-1$ of $W$ can be nonzero, and $W=0$ if $n=1$.

For $n\ge2$ we show that rows $1,\ldots,n-1$ also vanish.
Each column of $Z=W A_{N'}^{-\mathsf T}=A_{p^b}R$ belongs to $L_{p^b}$ and has zero entries at $0,b$.
By \eqref{eq:ends}, row $j$ of $Z$ has the form $m_{p^j,p^b}z_j^{\mathsf T}$ with $z_j$ integral for $0<j<n$.
Thus
\[
 0\le A_{N'}z_j\le\frac{u'_j}{m_{p^j,p^b}}v'
                  =\frac{u_j}{m_{p^j,p^n}}v' .
\]
Indeed, by \eqref{eq:cusp} and Theorem~\ref{thm:eta-smith}, both $u_j$ and $m_{p^j,p^n}$ are multiplied by $p^{\max(j,b-j)-\max(j,n-j)}$ at level $p^b$.
Since $S_u$ is minimal zero-sum and $u_0,u_n>0$, the pure zero-sum sequence $g_{p^j}^{[m_{p^j,p^n}]}$ cannot divide $S_u$.
Thus $u_j<m_{p^j,p^n}$, and minimality of $S_{v'}$ implies $A_{N'}z_j=0$.
Consequently either the original $W$ or its complement $u'(v')^{\mathsf T}-W$ is zero.
This proves global irreducibility by Theorem~\ref{thm:dictionary}.
For even $n$, Lemma~\ref{lem:bhattacharya-ends} yields the irreducibility of $\mathcal H_{p,n}$ and the required multiplicities $u_0=u_n=1$.
\end{proof}

For the products in \cite[(8.4)]{B26} let $N>1$ and suppose that for each $p^n\Vert N$ either $n$ is even or both $p$ and $n$ are odd with $n\ge5$.
These conditions exclude precisely the cases in \cite[(2.3)]{B26}.
If at most one prime has odd exponent in $N$, then $\mathop{\circledast}_{p^n\Vert N}\mathcal H_{p,n}$ is irreducible.
Indeed, for $p^n\Vert N$ with $n$ odd, $\mathcal H_{p,n}$ is irreducible by Lemma~\ref{lem:bhattacharya-ends}.
Starting with this factor or with $\eta_1$ if all exponents are even, we adjoin the factors with even exponents one at a time.
Each new prime power is coprime to the product of the previous levels, so Proposition~\ref{prop:ends} preserves global irreducibility at each step.
For odd $n$, however, Lemma~\ref{lem:bhattacharya-ends} yields $u_0+u_n=2(p+1)$ for $\mathcal H_{p,n}$, whereas Proposition~\ref{prop:ends} requires $u_0+u_n=p+1$.
Thus the case of two or more odd exponents is not settled by this argument.

\section{Change of level and separation of divisors}\label{sec:global}

For $N\mid M$, a form $f\in H_N$ may have divisors in $H_M$ that do not belong to $H_N$.
The multiplicities at level $M$ determine which divisors already belong to $H_N$.

\begin{proposition}\label{prop:level-lift}
Let $N\mid M$ and $y\in\Z^{\mathcal D_N}$.
Let $E$ extend an exponent vector at level $N$ by zeros at the divisors of $M$ that do not divide $N$.
For $u\mid M$ let $t=\gcd(u,N)$ and
\[
 b_u=\frac{M/\gcd(u^2,M)}{N/\gcd(u^2,N)} .
\]
Then $b_u$ is a positive integer and $(A_M E A_N^{-1}y)_u=b_u y_t$.
In particular, for $y\ge0$ the multiplicity of the label $u$ at level $M$ is $b_u$ times that of $t$ at level $N$.
The map $[y]\mapsto[A_M E A_N^{-1}y]$ is an injective homomorphism from $G_N$ to $G_M$.
\end{proposition}
\begin{proof}
For each prime $p$ let $v_p$ denote the $p$-adic valuation.
Since $N\mid M$, we have $v_p(M/\gcd(u^2,M))=\max\{0,v_p(M)-2v_p(u)\}\ge v_p(N/\gcd(u^2,N))$, so $b_u\in\N$.
For $d\mid N$ we have $\gcd(u,d)=\gcd(t,d)$ and $\gcd(u^2,N)=\gcd(t^2,N)$.
Thus $A_M(u,d)=b_u A_N(t,d)$ by \eqref{eq:cusp}, whence $(A_M E A_N^{-1}y)_u=b_u y_t$.
Since $E$ only adjoins zeros, for every $c\in\Z^{\mathcal D_N}$ we have
\[
 A_M E A_N^{-1}c\in L_M
 \quad\Longleftrightarrow\quad E A_N^{-1}c\text{ is integral}
 \quad\Longleftrightarrow\quad c\in L_N .
\]
Hence two vectors represent the same class in $G_N$ if and only if their transforms represent the same class in $G_M$.
\end{proof}

For $N\mid M$ let $E$ and $b_u$ be as in Proposition~\ref{prop:level-lift}.
For $f_x\in H_N$ let $y=A_Nx$ and $y'=A_ME x$.
If a zero-sum subsequence $S_{c'}\mid S_{y'}$ corresponds to a divisor in $H_N$ with multiplicities $c_t$, then $c'_u/b_u=c_t$ whenever $u\mid M$ and $\gcd(u,N)=t$, by Proposition~\ref{prop:level-lift}.
Conversely, suppose that for each $t\mid N$ all these quotients have a common integral value $c_t$.
Then $0\le c\le y$ and $[c]$ maps to $[c']=0$, so $\sigma(S_c)=0$ by injectivity.
Thus $S_c\mid S_y$ corresponds to the same divisor in $H_N$ by Theorem~\ref{thm:dictionary}.

\begin{proposition}\label{prop:stability}
Every $f\in H_\infty$ has only finitely many divisors and factorizations.
For $f\ne1$ let $N_f=\lcm\{\lev(U):U\mid f\text{ in }H_\infty,\ U\text{ irreducible}\}$, and let $N_1=1$.
For every multiple $M$ of $\lev(f)$ the following statements are equivalent.
\begin{enumerate}
\item $N_f\mid M$.
\item Every divisor of $f$ in $H_\infty$ belongs to $H_M$.
\item $\mathsf Z_M(f)=\mathsf Z_\infty(f)$, where we identify factors by their exponent vectors.
\end{enumerate}
Under these conditions the factorizations of every divisor of $f$ and the distances between them are the same in $H_M$ and $H_\infty$.
\end{proposition}
\begin{proof}
For $k=2\wt(f)\ge2$, Lemma~\ref{lem:factor-levels}\,\eqref{item:weight-level} shows that every divisor of $f$ has level dividing $\lcm(\lev(f),\mathcal M_{k-1})$.
By Theorem~\ref{thm:dictionary}, the multiplicities of a divisor at level $\lcm(\lev(f),\mathcal M_{k-1})$ are bounded by those of $f$, so there are only finitely many divisors.
Each factorization has length at most $k$ since every nonunit has weight at least $1/2$.
If $2\wt(f)\le1$, then $f$ is either $1$ or irreducible.

We prove the equivalence of the three conditions.
If $N_f\mid M$, every global divisor belongs to $H_M$, since each is a product of irreducible divisors of $f$.
This argument also shows that $\lev(f)\mid N_f$.
Under the second condition every global splitting of a divisor of $f$ occurs in $H_M$, since the two factors divide $f$.
Thus each $a\mid f$ in $H_\infty$ is an atom of $H_M$ if and only if $a$ is globally irreducible.
Consequently $\mathsf Z_M(a)=\mathsf Z_\infty(a)$ for every $a\mid f$, including $a=f$.
The distances agree since the same factors cancel with the same multiplicities in both monoids.
Conversely, if $U\mid f$ is irreducible, adjoining $U$ to a factorization of $f/U$ in $H_\infty$ yields a factorization of $f$.
By the third condition $U\in H_M$, so $\lev(U)\mid M$ for every such $U$ and hence $N_f\mid M$.
\end{proof}

In Remark~\ref{rem:example} we obtained $\mathsf L_3(F)=\{2,4\}$ and $\mathsf c_3(F)=4$.
A factorization of length three in $H_{18}$ lowers the catenary degree to three.

\begin{proposition}\label{prop:bridge}
For $F=\eta_1^2\eta_3^2$ and every $M$ divisible by $18$ we have
\[
 \mathsf L_M(F)=\mathsf L_\infty(F)=\{2,3,4\},\qquad
 \mathsf c_M(F)=\mathsf c_\infty(F)=3 .
\]
\end{proposition}
\begin{proof}
We first determine the lengths of factorizations of $F$.
Both factorizations in Remark~\ref{rem:example} are global, since the two axial generators are irreducible by Theorem~\ref{thm:tensor} and $\eta_1,\eta_3$ have weight $1/2$.
In $H_{18}$ we have $F=ABW$, where
\[
 A=\frac{\eta_1^2}{\eta_2},\qquad
 B=\frac{\eta_6^2\eta_9}{\eta_3\eta_{18}},\qquad
 W=\frac{\eta_2\eta_3^3\eta_{18}}{\eta_6^2\eta_9}.
\]
In the order $1,2,3,6,9,18$ the three multiplicity vectors are $(27,0,3,0,3,0)$, $(1,8,1,8,9,0)$ and $(20,16,12,0,4,8)$ by \eqref{eq:cusp}. Thus all three forms are holomorphic and $A,B$ have weight $1/2$.

We prove that $W$ is irreducible.
Let
\[
 P=\frac{\eta_1^2\eta_6}{\eta_2\eta_3},\qquad
 Q=\frac{\eta_2\eta_3^2}{\eta_1\eta_6}.
\]
By \eqref{eq:cusp}, the multiplicity vectors of $P$ and $Q$ at level $6$ in the order $1,2,3,6$ are $(8,1,0,3)^{\mathsf T}$ and $(0,3,8,1)^{\mathsf T}$.
Thus $P$ and $Q$ are holomorphic of weight $1/2$.
Since $\wt(W)=1$, a nontrivial decomposition of $W$ would have two factors of weight $1/2$.
The exponents of $\eta_3$ in these factors sum to $3$, so one factor has exponent at least $2$ and its scale divides $3$.
By Lemma~\ref{lem:half-weight}, a primitive factor with exponent at least $2$ at $\eta_3$ must be $Q$.
For a factor of scale $3$, the corresponding primitive form has exponent at least $2$ at $\eta_1$, so the factor must be $A(3z)$ or $P(3z)$.
All three forms belong to $H_{18}$.
By \eqref{eq:cusp}, the multiplicity at $6$ is $1$ for $Q$ and $P(3z)$ but $0$ for $W$, and the multiplicity at $9$ is $9$ for $A(3z)$ but $4$ for $W$.
Thus none of the three forms divides $W$, and $ABW$ is a factorization of length three.
Since $\wt(F)=2$ and every nonconstant factor has weight at least $1/2$, the only lengths in $H_\infty$ and in $H_M$ for $18\mid M$ are $2,3,4$.

We show that every factorization of $F$ of length four contains $\eta_1$, $A$ or $P$.
Assume to the contrary that some factorization of length four contains none of these factors.
Each factor has weight $1/2$ since $\wt(F)=2$.
For each factor $f_x$ let $x_d$ denote the exponent of $\eta_d$ as in Lemma~\ref{lem:half-weight}.
If $x_1>0$, then $f_x$ is primitive and $f_x\notin\{\eta_1,A,P\}$, so Lemma~\ref{lem:half-weight} implies $x_1=1$, $x_2\le-1$ and $x_3\le0$.

The four exponents of $\eta_1$ sum to $2$, so either two or three factors have $x_1=1$.
If three factors have $x_1=1$, then the fourth has $x_1=-1$ and $x_3\ge2$, since the first three have $x_3\le0$ and the exponents of $\eta_3$ sum to $2$.
Hence the fourth factor is primitive and equals $Q$ by Lemma~\ref{lem:half-weight}.
The exponent of $\eta_2$ in $F$ would be at most $1-3=-2$, contrary to $F=\eta_1^2\eta_3^2$.

Suppose that exactly two factors have $x_1=1$.
The other two have $x_1=0$ since their nonpositive exponents of $\eta_1$ sum to zero.
Both have scale greater than $1$ by Lemma~\ref{lem:half-weight}.
Together they must contribute at least $2$ to each of the exponents of $\eta_2$ and $\eta_3$.
Since no scale greater than $1$ divides both $2$ and $3$, one factor has scale $2$ and the other has scale $3$.
For $d\in\{2,3\}$ the exponent of $\eta_d$ in the factor of scale $d$ equals the exponent of $\eta_1$ in the corresponding primitive form, which is at most $2$ by Lemma~\ref{lem:half-weight}.
Thus the factor of scale $3$ contributes exactly $2$ at $\eta_3$, forcing $x_3=0$ and hence $x_4=1$ in both factors with $x_1=1$.
The factor of scale $2$ contributes exactly $2$ at $\eta_2$, so it is $A(2z)$ or $P(2z)$ and has exponent $-1$ at $\eta_4$.
The factor of scale $3$ contributes nothing at $\eta_4$ since $3\nmid4$.
The exponent of $\eta_4$ in $F$ would be $1+1-1=1$, contrary to $F=\eta_1^2\eta_3^2$.

We prove the upper bound three for the catenary degree in $H_\infty$ and in $H_M$ for $18\mid M$.
Any two factorizations of length at most three are at distance at most three.
Since $A\eta_2=\eta_1^2$ and $PQ=\eta_1\eta_3$, the factorizations
\[
 A\cdot\eta_2\cdot\eta_3\cdot\eta_3,\qquad
 \eta_1\cdot\eta_1\cdot\eta_3\cdot\eta_3,\qquad
 P\cdot Q\cdot\eta_1\cdot\eta_3
\]
belong to $\mathsf Z_{18}(F)$.
All three contain $\eta_3$ and hence have pairwise distance at most three.
The factorization $A\cdot\eta_2\cdot\eta_3\cdot\eta_3$ also shares $A$ with $ABW$.
Every factorization of length four shares $A$, $\eta_1$ or $P$ with one of the three displayed factorizations.
Cancelling a common factor reduces both lengths to at most three, so every factorization can be joined to $ABW$ as required.
Conversely, a factorization of length two cannot share a factor with a longer one, since cancellation would decompose an atom.
Thus in any chain from length two to length three, the first change of length has distance at least three.
Hence $\mathsf c_M(F)=\mathsf c_\infty(F)=3$.
\end{proof}

For sets of lengths $L_1,L_2$ let $L_1+L_2=\{a+b:a\in L_1,\ b\in L_2\}$.

\begin{theorem}\label{thm:separation}
Let $f,g\in H_\infty$.
For every sufficiently large prime $q$, each divisor of $f(z)g(qz)$ in $H_\infty$ has a unique representation $a(z)b(qz)$ with $a\mid f$ and $b\mid g$ in $H_\infty$.
The map $(a,b)\mapsto a(z)b(qz)$ is an order isomorphism when the pairs are ordered by divisibility in each component.
In particular,
\[
\begin{aligned}
 \mathsf Z_\infty(f(z)g(qz))&\simeq\mathsf Z_\infty(f)\times\mathsf Z_\infty(g),\\
 \mathsf L_\infty(f(z)g(qz))&=\mathsf L_\infty(f)+\mathsf L_\infty(g),\\
 \mathsf c_\infty(f(z)g(qz))&=\max\{\mathsf c_\infty(f),\mathsf c_\infty(g)\}.
\end{aligned}
\]
\end{theorem}
\begin{proof}
We first find an integer $D$ independent of $q$ such that all divisors of $fg$ belong to $H_D$ and all divisors of $f(z)g(qz)$ belong to $H_{Dq}$.
Let $N$ be a common multiple of $\lev(f)$ and $\lev(g)$ and let $k=2\wt(fg)$.
If $k=0$, then $f=g=1$ and the assertion follows.
For $k=1$ each product has only two divisors, so $D=N$ suffices.
For $k\ge2$ let $D=\lcm(N,\mathcal M_{k-1})$.
Both products have weight $k/2$, with $\lev(fg)\mid N$ and $\lev(f(z)g(qz))\mid Nq$.
By Lemma~\ref{lem:factor-levels}\,\eqref{item:weight-level}, the level of each divisor of $fg$ divides $D$ and that of each divisor of $f(z)g(qz)$ divides $\lcm(Nq,\mathcal M_{k-1})$, a divisor of $Dq$.

For $q>D$ the divisors of $Dq$ form the disjoint union $\mathcal D_D\sqcup q\mathcal D_D$.
Let $x,y$ be the exponent columns of $f,g$ at level $D$ and let $A=A_D$, $X=Ax$ and $Y=Ay$.
For a divisor of $f(z)g(qz)$ denote the exponents of $\eta_d$ and $\eta_{qd}$ by $u_d$ and $v_d$ for $d\mid D$.
By \eqref{eq:cusp}, $A_{Dq}=A_D\otimes A_q$, where $A_q$ has diagonal entries $q$ and off-diagonal entries $1$.
Thus the multiplicities of the divisor satisfy
\[
     0\le qAu+Av\le qX+Y,\qquad
     0\le Au+qAv\le X+qY .
\]
Multiplying $qAu+Av\ge0$ by $q$ and subtracting $Au+qAv\le X+qY$ yields $(q^2-1)Au\ge-X-qY$.
Interchanging $(u,X)$ and $(v,Y)$ yields $(q^2-1)Av\ge-qX-Y$.
Suppose also that $q>1+\max_{i\mid D}\{X_i,Y_i\}$.
Then $X_i+qY_i$ and $qX_i+Y_i$ are both less than $(q+1)(q-1)$, so every entry of $Au$ and $Av$ is an integer greater than $-1$.
Thus $Au,Av\ge0$.
The complementary divisor has exponent columns $x-u,y-v$, whence $X-Au,Y-Av\ge0$ by the same argument.
Conversely, $0\le Au\le X$ and $0\le Av\le Y$ imply both multiplicity bounds at level $Dq$.
Thus $a=f_u\mid f$ and $b=f_v\mid g$, and the representation $a(z)b(qz)$ is unique since $\mathcal D_D\cap q\mathcal D_D=\varnothing$.

For $a_i\mid f$ and $b_i\mid g$ with $i=1,2$, suppose $a_1(z)b_1(qz)\mid a_2(z)b_2(qz)$.
The quotient divides $f(z)g(qz)$.
Its exponent columns are those of $a_2/a_1$ and $b_2/b_1$, so both quotients are holomorphic.
Hence $a_1\mid a_2$ and $b_1\mid b_2$, and the converse follows by multiplication.
The irreducible divisors of $f(z)g(qz)$ therefore correspond precisely to the pairs $(U,1)$ with $U\mid f$ irreducible and $(1,V)$ with $V\mid g$ irreducible.
Grouping the factors of each type recovers a factorization of $f$ and one of $g$, and their lengths add.

For the upper bound on the catenary degree, join two pairs of factorizations by first changing the factorization of $f$ along a chain and then that of $g$.
The unchanged factors cancel at each step, so we can keep all distances at most $\max\{\mathsf c_\infty(f),\mathsf c_\infty(g)\}$.
Conversely, pair any two factorizations of $f$ with the same factorization of $g$ and project a chain between the pairs onto the first component.
Since common factors cancel separately in the two components, projection cannot increase any distance.
Thus $\mathsf c_\infty(f)\le\mathsf c_\infty(f(z)g(qz))$, and projection onto the second component proves the same bound for $\mathsf c_\infty(g)$.
\end{proof}

\section{Global sets of lengths and catenary degrees}\label{sec:realize}

We construct a form with exactly two factorizations at level $2^r$.
The divisors of $\eta_1^2$ and $\eta_1^3$ at odd levels will allow us to exclude further factorizations at multiples of $2^r$.

\begin{lemma}\label{lem:odd-small}
Let $M$ be odd, $B=A_M$ and $e=e_1$, where $e_d$ is the standard basis vector of $\Z^{\mathcal D_M}$ at the divisor $d$.
The integral solutions of $0\le Bw\le 2Be$ are $0,e,2e$.
The integral solutions of $0\le Bw\le 3Be$ are
\[
 0,\ e,\ 2e,\ 3e,\ e_3,\ 3e-e_3,
\]
where $e_3$ and $3e-e_3$ are included only when $3\mid M$.
In particular, if $w$ is integral and $0<Bw<3Be$ entrywise, then $w=e$ or $w=2e$.
\end{lemma}
\begin{proof}
For $k\in\{2,3\}$, an integral vector $w$ satisfies $0\le Bw\le kBe$ if and only if $f_w\mid\eta_1^k$ in $H_M$.
Suppose $f_w$ and $\eta_1^k/f_w$ are both nonconstant.
By \eqref{eq:valence}, $2\wt(f_w)$ and $2\wt(\eta_1^k/f_w)$ are positive integers with sum $k\le3$, so one factor has weight $1/2$.
The primitive form of this factor has odd level, whence the factor is $\eta_d$ for some $d\mid M$ by Lemma~\ref{lem:half-weight}.
By \eqref{eq:cusp},
\[
 \frac{(Be_d)_t}{(Be)_t}=\frac{\gcd(t,d)^2}{d}\qquad(t\mid M).
\]
The maximum over $t\mid M$ is $d$, attained at $t=d$.
Thus $d\le k$ and, since $M$ is odd, either $d=1$ or $d=k=3$.
The vectors $e_d,ke-e_d$ together with $0,ke$ yield the two lists.
For $d=k=3$ we have $(Be_3)_3=3(Be)_3$ and $(B(3e-e_3))_3=0$, so neither vector satisfies the strict inequalities.
\end{proof}

\begin{theorem}\label{thm:rigidity}
Let $m\ge1$ be an integer and let $r=2\max\{2,m\}$.
There exists $F\in H_{2^r}$ such that every divisor of $F$ in $H_\infty$ belongs to $H_{2^r}$ and $F$ has exactly two global factorizations, of lengths $2$ and $m+2$.
The distance between these factorizations is $m+2$.
In particular,
\[
  \mathsf L_\infty(F)=\{2,m+2\},\qquad \mathsf c_\infty(F)=m+2.
\]
\end{theorem}
\begin{proof}
We first describe the minimal zero-sum sequences at level $2^r$ whose two endpoint multiplicities are at most three.
For $0<i<r$ let $d_i=\ord(g_{2^i})=3\cdot2^{\max(i,r-i)}$ and $E_i=g_{2^i}^{[d_i]}$, where the formula for $d_i$ follows from Theorem~\ref{thm:eta-smith}.
If $S_c$ is zero-sum with $s=c_r$ and $b=c_0$, then $b\equiv2^rs\equiv s\pmod3$ by Proposition~\ref{prop:endpoint-test}, since $r$ is even.
For $0\le s,b\le3$ with $s\equiv b\pmod3$, let $U(s,b)$ be the unique zero-sum sequence $S_c$ with $c_r=s$, $c_0=b$ and $c_i<d_i$ for $0<i<r$.
In particular, $U(0,0)=1$.
A minimal zero-sum sequence $S_c$ with $c_r,c_0\le3$ equals $U(c_r,c_0)$ unless $c_i\ge d_i$ for some $0<i<r$.
In that case $E_i\mid S_c$, so $S_c=E_i$.

\emph{The case $m\ge2$.}
Let $r=2m$ and $U=U(1,1)$, and let $F\in H_{2^r}$ correspond to $U^2$ by Theorem~\ref{thm:dictionary}.
For every zero-sum subsequence of $U^2$, the congruence $s\equiv b\pmod3$ and $0\le s,b\le2$ imply $(s,b)\in\{(0,0),(1,1),(2,2)\}$.
Since $E_i\nmid U$ for all $0<i<r$, the only zero-sum subsequences of $U$ are $1$ and $U$.
Thus $U$ is minimal and is the only minimal zero-sum subsequence of $U^2$ with $(s,b)=(1,1)$.

We now determine when $E_i\mid U^2$, or equivalently, when the multiplicity $u_i$ of $U$ at $i$ satisfies $2u_i\ge d_i$.
For $1\le i\le m$ let $s_i=\sum_{j=0}^{\lfloor(i-1)/2\rfloor}4^j$.
Reflection preserves the endpoint multiplicities of $U$ and $d_i=d_{r-i}$, so uniqueness in Proposition~\ref{prop:endpoint-test} implies $u_i=u_{r-i}$.
For $s=b=1$, \eqref{eq:ends} yields
\[
 u_i=u_{r-i}=1+3\cdot2^{r-2i}(2^i-s_i).
\]
Indeed, $u_i\equiv1-2^{r-2i}(4^i-1)\pmod{d_i}$.
In $(4^i-1)/3=\sum_{j=0}^{i-1}4^j$, the summands with $2j\ge i$ are divisible by $2^i$.
Thus $(4^i-1)/3\equiv s_i\pmod{2^i}$, and $0<s_i<2^i$ determines the representative $0\le u_i<d_i$.
Hence $2u_i\ge d_i$ precisely when $3\cdot2^{r-2i}(s_i-2^{i-1})\le1$.
For even $i$ we have $s_i=(2^i-1)/3<2^{i-1}$.
For $i=1$ we have equality $s_i=2^{i-1}$, whereas for odd $i\ge3$ we have $s_i\ge2^{i-1}+1$.
Thus $E_i\mid U^2$ precisely for $i$ in the set
\[
 J=\{1,r-1\}\cup\{2,4,\ldots,r-2\},\qquad |J|=m+1,
\]
and $E_i^2\nmid U^2$ since $u_i<d_i$.

Let $V=U^2(\prod_{i\in J}E_i)^{-1}$.
Both endpoint multiplicities of $V$ are two and its multiplicity at each interior index $i$ is less than $d_i$, so $V=U(2,2)$.
For each $i\in J$ the multiplicity of $V$ at $i$ is $2u_i-d_i<u_i$, so $U\nmid V$.
No $E_i$ divides $V$, and the list of possible ends proves that $V$ is minimal.
A partition containing $U$ has remainder $U$.
Every other partition must contain $V$, since some part has nonzero ends.
The remaining parts are precisely the $E_i$ with $i\in J$.
Thus the two partitions are
\[
 U\cdot U=V\prod_{i\in J}E_i .
\]

\emph{The case $m=1$.}
Let $r=4$ and let $F$ have multiplicity vector $(3,15,18,15,3)^{\mathsf T}$ at level $16$.
The two partitions of this vector are
\[
 \begin{aligned}
 &(1,13,10,13,1)+(2,2,8,2,2)\\
 &\qquad=(3,3,3,12,0)+(0,12,3,3,3)+(0,0,12,0,0).
 \end{aligned}
\]
The two parts on the left are $U(1,1)$ and $U(2,2)$, denoted by $U,V$ in the case $m=2$.
By Proposition~\ref{prop:endpoint-test} the right side consists of $U(0,3),U(3,0),E_2$.
Each of the three parts has cross number one, using the orders $24,24,12,24,24$.
Thus each has weight $1/2$ by \eqref{eq:cross} and is minimal.

We show that $F$ has no further factorizations at level $16$.
The only pure minimal zero-sum subsequence is $E_2$.
The nonzero endpoint pairs allowed by $s\equiv b\pmod3$ are $(1,1),(2,2),(0,3),(3,0),(3,3)$.
No minimal part has endpoints $(3,3)$ since $U(3,3)=U(0,3)U(3,0)$.
If either $U(0,3)$ or $U(3,0)$ occurs, the other is forced by the ends and the remainder is $E_2$.
Otherwise the ends require $UV$ or $U^3$.
The multiplicity of $U^3$ at position $1$ is $39>15$, so only $UV$ is possible.

In both cases we show that every divisor of $F$ in $H_\infty$ belongs to $H_{2^r}$.
Let $F=fg$ in $H_\infty$ and let $2^aM$ be a common level of $f,g$ with $a\ge r$ and $M$ odd.
Let $Z$ be the exponent matrix of $f$, where $Z_{i,d}$ is the exponent of $\eta_{2^i d}$ for $0\le i\le a$ and $d\mid M$.
Denote by $w_i$ the transpose of row $i$ of $A_{2^a}Z$ and by $y$ the multiplicity vector of $F$ at level $2^a$.
Since the exponents of $F$ vanish except at powers of two, the multiplicity matrices of $F$ and $f$ at level $2^aM$ are $y(Be)^{\mathsf T}$ and $A_{2^a}ZB^{\mathsf T}$ by \eqref{eq:cusp}, where $B,e$ are as in Lemma~\ref{lem:odd-small}.
The nonnegativity of the cusp orders of $f$ and $g$ implies
\begin{equation}\label{eq:oddrows}
                  0\le Bw_i\le y_i Be\qquad(0\le i\le a).
\end{equation}

We first show that $f,g\in H_{2^rM}$.
If $a>r$, the entries in column $j$ of rows $a-1$ and $a$ of $A_{2^a}$ are both $2^j$ for $0\le j<a$.
Since $F\in H_{2^r}$, we have $y_{a-1}=y_a=2$ for $m\ge2$ and $y_{a-1}=y_a=3$ for $m=1$.
By \eqref{eq:oddrows} and Lemma~\ref{lem:odd-small}, each entry of $w_a-w_{a-1}$ has absolute value at most $3$.
Since $A_{2^a}(a,a)-A_{2^a}(a-1,a)=2^a-2^{a-2}$, the vector $w_a-w_{a-1}$ is $3\cdot2^{a-2}$ times the transpose of row $a$ of $Z$.
Since $3\cdot2^{a-2}>3$, this row vanishes, as does the corresponding row for $g=F/f$.
Thus $f,g\in H_{2^{a-1}M}$, and repetition reduces $a$ to $r$.
After each reduction we omit the last row of $Z$ and recompute $y$ and the $w_i$ at the lower level, with $M,B,e$ unchanged.

We next prove that $w_0,w_r\in\Z e$.
For $m\ge2$ this follows from \eqref{eq:oddrows} and Lemma~\ref{lem:odd-small}, since $y_0=y_r=2$.
Suppose $m=1$, so $r=4$ and $y_0=y_4=3$.
Every column of $A_{16}Z$ belongs to $L_{16}$, so $w_0\equiv w_4\pmod3$ by \eqref{eq:ends}.
Assume to the contrary that one of $w_0,w_4$ is not a multiple of $e$.
By Lemma~\ref{lem:odd-small}, we have $3\mid M$ and $w_0=w_4\in\{e_3,3e-e_3\}$, since the entries at $3$ of $e_3$ and $3e-e_3$ are distinct and nonzero modulo $3$.
Interchanging $f$ and $g$ replaces each endpoint vector $w_i$ by $3e-w_i$, so we may assume $w_0=w_4=e_3$.
For $i=1$, \eqref{eq:ends} yields $w_1\equiv (4+1-16)e_3\equiv13e_3\pmod{24}$.
Thus $w_1=13e_3+24z$ for some integral vector $z$ and \eqref{eq:oddrows} yields
\[
        0\le 13Be_3+24Bz\le15Be .
\]
Since $\tfrac13Be\le Be_3\le3Be$, we have $\tfrac38Be\le B(2e+z)\le\tfrac{21}{8}Be$.
Hence $z=0$ or $z=-e$ by Lemma~\ref{lem:odd-small}.
For $z=0$, the inequality $13Be_3\le15Be$ at $t=3$ would imply $39\le15$.
For $z=-e$, the inequality $13Be_3-24Be\ge0$ at $t=1$ would imply $13/3-24\ge0$, a contradiction.

It remains to show that $w_i$ is a multiple of $e$ for $0<i<r$.
In every column of $A_{2^r}Z$ indexed by $d\ne1$ both endpoint entries vanish, so the entry in row $i$ is divisible by $d_i$ by \eqref{eq:ends}.
Let $b_i$ be the residue of the entry in column $1$ modulo $d_i$ with $0\le b_i<d_i$.
Then $w_i=b_i e+d_i z_i$ for some integral vector $z_i$.
For $m\ge2$ we have $y_i=2u_i<2d_i$.
For $m=1$ the same inequality follows from $y_1=y_3=15$, $y_2=18$, $d_1=d_3=24$ and $d_2=12$.
Hence \eqref{eq:oddrows} yields
\[
  -Be<-\frac{b_i}{d_i}Be\le Bz_i\le \frac{y_i-b_i}{d_i}Be<2Be .
\]
Thus $0<B(e+z_i)<3Be$, so $z_i$ is a multiple of $e$ by Lemma~\ref{lem:odd-small}. Invertibility of $A_{2^r}$ now forces every column of $Z$ except the one at $1$ to vanish.

Thus every divisor of $F$ in $H_\infty$ has level dividing $2^r$.
By Proposition~\ref{prop:stability} the two partitions at level $2^r$ account for all global factorizations of $F$.
They have no common part, so their distance is $m+2$.
Every chain between them must contain this step.
\end{proof}

\begin{proof}[Proof of Theorem~\ref{thm:main}]
Let $m=b-a$ and let $F$ be the form in Theorem~\ref{thm:rigidity}.
The two factorizations of $F$ have lengths $2$ and $b-a+2$ and their distance is $b-a+2$.
Since $\eta_1$ has weight $1/2$, its only factorization has length one.
By Theorem~\ref{thm:separation} with $g=\eta_1$, multiplication by $\eta_q$ for a sufficiently large prime $q$ adds one to both lengths and preserves the number of factorizations and the catenary degree.
After $a-2$ such multiplications, each with a new prime, the lengths are $a$ and $b$ and the catenary degree is $b-a+2$.
\end{proof}

For subsets $A_1,\ldots,A_l$ of $\Z$ let $\sum_{i=1}^l A_i=\{a_1+\cdots+a_l:a_i\in A_i\text{ for }1\le i\le l\}$.

\begin{corollary}\label{cor:sumsets}
Let $l\ge1$, $h\in\N_0$ and $d_1,\ldots,d_l\in\N$.
There exists $f\in H_\infty$ with exactly $2^l$ factorizations such that
\[
 \mathsf L_\infty(f)=h+2l+\sum_{i=1}^l\{0,d_i\},\qquad
 \mathsf c_\infty(f)=2+\max_{1\le i\le l}d_i .
\]
\end{corollary}
\begin{proof}
For $1\le i\le l$ let $F_i$ be a form from Theorem~\ref{thm:rigidity} with $m=d_i$.
Starting with $F_1$, we multiply successively by $F_i(qz)$ for $2\le i\le l$, each time with a new prime $q$ sufficiently large for Theorem~\ref{thm:separation} with the current product and $F_i$.
The two choices for each $F_i$ yield $2^l$ distinct factorizations, even when some sums of lengths coincide.
The set of lengths is $\sum_{i=1}^l\{2,2+d_i\}$ and the catenary degree is $\max_{1\le i\le l}(2+d_i)$.
Multiplication by $h$ forms $\eta_q$ as in the proof of Theorem~\ref{thm:main} adds $h$ to every length and preserves the number of factorizations and the catenary degree.
\end{proof}

The elasticity of a nonunit $f\in H_\infty$ is $\rho_\infty(f)=\max\mathsf L_\infty(f)/\min\mathsf L_\infty(f)$.
Let $\Delta(H_\infty)$ be the set of all positive differences between consecutive lengths in $\mathsf L_\infty(f)$ as $f$ ranges over $H_\infty$ and let $\mathsf c(H_\infty)=\sup_{f\in H_\infty}\mathsf c_\infty(f)$.
Following the two-factor invariant of \cite{GGS}, let
\[
 \daleth(H_\infty)=\sup\big\{\min(\mathsf L_\infty(UV)\setminus\{2\})\colon
 U,V\ \text{irreducible},\ |\mathsf L_\infty(UV)|>1\big\}.
\]
The monoid $H_\infty$ is fully elastic if every rational number $q$ with $1\le q<\sup_{f\ne1}\rho_\infty(f)$ occurs as $\rho_\infty(f)$ for some $f\ne1$.

\begin{corollary}\label{thm:global-values}
The monoid $H_\infty$ is fully elastic. More precisely,
\[
 \begin{gathered}
 \{\rho_\infty(f)\colon 1\ne f\in H_\infty\}=\mathbb Q_{\ge1},\qquad
 \Delta(H_\infty)=\N,\qquad
 \daleth(H_\infty)=\mathsf c(H_\infty)=\infty,\\
 \{\mathsf c_\infty(f)\colon f\in H_\infty\}=\{0\}\cup\{2,3,\ldots\}.
 \end{gathered}
\]
\end{corollary}
\begin{proof}
Every rational number greater than one has the form $b/a$ with $2\le a<b$.
Theorem~\ref{thm:main} realizes each such ratio.
For $a=2$ it yields every positive gap $b-2$ and every $b\ge3$ both as a catenary degree and as the minimum length greater than two.
An irreducible has elasticity one and catenary degree zero.
The factorizations $\eta_1\cdot\eta_1$ and $(\eta_1^2/\eta_2)\cdot\eta_2$ of $\eta_1^2$ are distinct, and every factorization of $\eta_1^2$ has length two by weight.
Hence its catenary degree is two.
Distinct factorizations cannot have distance one, since after cancellation this would leave two distinct irreducibles representing the same form.
\end{proof}

In Theorem~\ref{thm:main} the form varies with the prescribed lengths.
Theorem~\ref{thm:tensor} yields arbitrarily large elasticities among the powers of each nonunit.

A submonoid $H$ of $H_\infty$ is divisor-closed if $a\mid f$ in $H_\infty$ and $f\in H$ imply $a\in H$.
Let $H,K$ be commutative cancellative monoids.
A homomorphism $\theta:H\to K$ is a transfer homomorphism if $K=\theta(H)K^\times$, $\theta^{-1}(K^\times)=H^\times$ and every decomposition $\theta(f)=bc$ lifts to $f=uv$ with $\theta(u)=b\varepsilon$ and $\theta(v)=c\varepsilon^{-1}$ for some $\varepsilon\in K^\times$ \cite[Definition~3.2.1]{GHK}.
Every transfer homomorphism $\theta:H\to K$ satisfies $\mathsf L_K(\theta(f))=\mathsf L_H(f)$ for all $f\in H$ \cite[Proposition~3.2.3(3)(b)]{GHK}.
A monoid admitting a transfer homomorphism to a Krull monoid is called a transfer Krull monoid.

\begin{theorem}\label{thm:nontransfer}
For every nonunit $f\in H_\infty$,
\[
                         \lim_{k\to\infty}\rho_\infty(f^k)=\infty .
\]
Let $H\ne\{1\}$ be a divisor-closed submonoid of $H_\infty$.
There is no homomorphism $\theta:H\to K$ to a Krull monoid $K$ such that $\mathsf L_K(\theta(f))=\mathsf L_H(f)$ for every $f\in H$.
In particular, neither $H_\infty$ nor any of its nontrivial divisor-closed submonoids is a transfer Krull monoid.
\end{theorem}
\begin{proof}
For every irreducible $U\in H_\infty$ and every prime $q\nmid\lev(U)$ we have $2\in\mathsf L_\infty(U^q)$.
Indeed, $\eta_1^q/\eta_q$ is the axial generator at denominator $1$ of level $q$ with multiplicities $(q^2-1,0)$, and $\eta_q$ has weight $1/2$.
Multiplying $\eta_1^q=(\eta_1^q/\eta_q)\eta_q$ by $U$ under $\circledast$, we obtain
\[
 U(z)^q=\frac{U(z)^q}{U(qz)}\cdot U(qz),
\]
where both factors are irreducible by Theorem~\ref{thm:tensor}.

Let $f=U_1\cdot\ldots\cdot U_l$ be a factorization of $f\ne1$ and let $q$ be a prime with $q\nmid\prod_{i=1}^l\lev(U_i)$.
For $k=aq+r\ge1$ with $0\le r<q$, each $U_i^k=(U_i^q)^aU_i^r$ has a factorization of length $2a+r$ since $2\in\mathsf L_\infty(U_i^q)$.
The product of these factorizations and the $k$-fold repetition of the original one show that
\[
 \min\mathsf L_\infty(f^k)\le (2a+r)l,\qquad
 \max\mathsf L_\infty(f^k)\ge kl .
\]
For each such prime $q$, we have $k/(2a+r)=(aq+r)/(2a+r)\to q/2$ as $k\to\infty$.
Thus $\liminf_{k\to\infty}\rho_\infty(f^k)\ge q/2$, and $q$ can be arbitrarily large.

We next bound the elasticities of the powers of a nonunit $b$ in a Krull monoid $K$ with divisor theory $\varphi$.
For each atom $U$ dividing a power of $b$, we have $\supp(\varphi(U))\subseteq P=\supp(\varphi(b))$.
For two such atoms $U,V$, the relation $\varphi(U)\mid\varphi(V)$ implies $U\mid V$, so $U$ and $V$ differ by a unit and $\varphi(U)=\varphi(V)$.
Thus the distinct exponent vectors of the $\varphi(U)$ are pairwise incomparable in the componentwise order on $\N_0^P$.
By Dickson's lemma every set of pairwise incomparable vectors in $\N_0^P$ is finite for finite $P$.
Hence the lengths $|\varphi(U)|$ for atoms $U$ dividing powers of $b$ have a finite maximum $B$.
In a factorization of $b^k$ of length $l$, the $l$ integers $|\varphi(U)|$ lie between $1$ and $B$ and have sum $k|\varphi(b)|$.
Thus $k|\varphi(b)|/B\le l\le k|\varphi(b)|$ and the elasticity of $b^k$ is at most $B$.

Let $H\ne\{1\}$ be a divisor-closed submonoid of $H_\infty$ and let $1\ne f\in H$.
By divisor-closedness, every decomposition of $f^k$ in $H_\infty$ is a decomposition in $H$, and the same holds for every divisor of $f^k$.
Hence $\mathsf L_H(f^k)=\mathsf L_\infty(f^k)$.
Suppose that a homomorphism $\theta:H\to K$ to a Krull monoid preserves sets of lengths.
Since $0\notin\mathsf L_H(f)=\mathsf L_K(\theta(f))$, the element $\theta(f)$ is a nonunit.
Moreover, $\mathsf L_K(\theta(f)^k)=\mathsf L_\infty(f^k)$ for every $k\in\N$.
The elasticities of the powers of $\theta(f)$ are bounded, whereas $\rho_\infty(f^k)\to\infty$, a contradiction.
\end{proof}

Each set of lengths in Corollary~\ref{cor:sumsets} is symmetric about the midpoint of its smallest and largest elements, since we may replace each summand $a_i\in\{0,d_i\}$ by $d_i-a_i$.
Thus the construction does not yield a three-element set with unequal successive differences.

\emph{Does every finite nonempty subset $L$ of $\{2,3,\ldots\}$ occur as $\mathsf L_\infty(f)$ for some $f\in H_\infty$?}

\section{Eta quotients in string theory, lattice coding and percolation}\label{sec:chl}

The eta quotient associated with the Chaudhuri--Hockney--Lykken (CHL) model in \cite[Table~1]{PV} has exponent vector $(4,-2,-2,4)$ in the order $1,2,4,8$.
For states preserving half the supersymmetry, Persson and Volpato \cite[(1.16)--(1.18)]{PV} express the half-BPS index of this model in terms of the integers $c(n)$ defined by
\[
 \frac{1}{f(z)}=\sum_{n\ge-1}c(n)q^n,\qquad
 f=\frac{\eta_1^4\eta_8^4}{\eta_2^2\eta_4^2},\qquad q=e^{2\pi iz}.
\]
By \eqref{eq:cusp}, $f\in H_8$ with multiplicity vector $(24,0,0,24)^{\mathsf T}$.
Since $\eta_1$ and $\eta_8$ both have exponent $4$, Theorem~\ref{thm:split} with $p=2$ yields a nontrivial decomposition of $f$ in $H_8$.

\begin{proposition}\label{prop:chl}
Let $U=\eta_1^2/\eta_2$ and $V=\eta_8^2/\eta_4$.
For every $m\ge1$, the only factorization of $f^m$ in $H_8$ is $U^{2m}V^{2m}$.
For every odd prime $p$, $f^p$ has exactly nine factorizations in $H_{8p}$, all into globally irreducible factors, and
\[
 \mathsf L_{8p}(f^p)=\{4p-j(p-2):j\in\{0,1,2,3,4\}\}.
\]
\end{proposition}
\begin{proof}
We first determine the minimal zero-sum subsequences at level $8$.
The multiplicity vector of $f^m$ is $(24m,0,0,24m)^{\mathsf T}$, so a subsequence has multiplicities $(a,0,0,b)^{\mathsf T}$ with $0\le a,b\le24m$.
By Theorem~\ref{thm:eta-smith},
\begin{equation}\label{eq:chl-inverse}
 A_8^{-1}(a,0,0,b)^{\mathsf T}=\tfrac1{12}(2a,-a,-b,2b)^{\mathsf T}.
\end{equation}
The vector on the right is integral if and only if $12\mid a$ and $12\mid b$.
Among the nonzero pairs satisfying these conditions, only $(12,0)$ and $(0,12)$ are minimal in the componentwise order.
They correspond to $U$ and $V$ by \eqref{eq:chl-inverse}.
Each pair has multiplicity $24m/12=2m$ in every partition, so $U^{2m}V^{2m}$ is the only factorization in $H_8$ by Theorem~\ref{thm:dictionary}.

For $H_{8p}$ we show that the rows indexed by $1$ and $8$ can be partitioned independently.
With row indices $1,2,4,8$ and column indices $1,p$, the multiplicity matrix of $f^p$ is $(24p,0,0,24p)^{\mathsf T}(p,1)$ by \eqref{eq:cusp}.
Let $Y$ be the multiplicity matrix of a subsequence and let $u,v$ be the first and last rows of $YA_p^{-\mathsf T}$.
The two middle rows of $Y$ vanish, so by \eqref{eq:chl-inverse} the rows of $A_8^{-1}YA_p^{-\mathsf T}$ are $2u/12,-u/12,-v/12,2v/12$.
Thus $S_Y$ is zero-sum if and only if $u/12$ and $v/12$ are integral.
Equivalently, each end row of $Y$ has the form $12(b,s)$ with $(b,s)^{\mathsf T}\in L_p$.
If both end rows of a zero-sum sequence are nonzero, each row alone determines a nonempty proper zero-sum subsequence.
Hence a minimal zero-sum subsequence is supported on a single row.

After division by $12$, both end rows of the multiplicity matrix of $f^p$ are equal to $(2p^2,2p)$.
We determine the minimal nonzero pairs with $0\le b\le2p^2$, $0\le s\le2p$ and $(b,s)^{\mathsf T}\in L_p$.
By Proposition~\ref{prop:endpoint-test}, the condition on $(b,s)^{\mathsf T}$ is $b\equiv ps\pmod{p^2-1}$.
For $b=0$ this implies $p^2-1\mid s$, whence $s=0$ since $2p<p^2-1$.
For $s=0$ the only minimal pair is $(p^2-1,0)$.
If $1\le b,s<p$, then $b<p\le ps<p^2-1$, contrary to the congruence.
Thus every solution with $b,s>0$ satisfies $b\ge p$ or $s\ge p$.
The pairs $(p,1)$ and $(1,p)$ satisfy the congruence and are therefore the only minimal pairs with both entries positive.

Suppose a partition of $(2p^2,2p)$ contains $i$ parts equal to $(1,p)$.
Comparison of the second entries yields $0\le i\le2$ and the multiplicity $2p-pi$ of $(p,1)$.
The first entries of these parts sum to $i+p(2p-pi)$, leaving $2p^2-i-p(2p-pi)=i(p^2-1)$.
Thus the partitions are
\[
 (2p^2,2p)=(2p-pi)(p,1)+i(1,p)+i(p^2-1,0),\qquad i\in\{0,1,2\}.
\]
The number of parts in one row is $2p-pi+2i=2p-i(p-2)$.
The two rows have different labels, so the three choices for each row yield nine distinct factorizations by Theorem~\ref{thm:dictionary}.
The sum of the two indices assumes every value from $0$ to $4$, proving the formula for $\mathsf L_{8p}(f^p)$.

We now identify the factors in $H_\infty$.
Let $W$ be the axial generator at the row under consideration, so $W=U$ for row $1$ and $W=V$ for row $8$.
The three pairs $(p,1),(1,p),(p^2-1,0)$ correspond in order to
\[
 W(z),\qquad W(pz),\qquad W(z)^p/W(pz).
\]
Indeed, the multiplicity vectors of $\eta_1,\eta_p,\eta_1^p/\eta_p$ at level $p$ are $(p,1),(1,p),(p^2-1,0)$.
The multiplicity vector of $W$ at level $8$ has a single nonzero entry, equal to $12$.
Thus the product under $\circledast$ with $W$ places each pair in the row of $W$ and multiplies both entries by $12$.
Both $W(z)$ and $W(pz)$ are irreducible since they have weight $1/2$.
Since $\gcd(8,p)=1$ and $\eta_1^p/\eta_p$ is the axial generator at denominator $1$ of level $p$, Theorem~\ref{thm:tensor} proves that $(\eta_1^p/\eta_p)\circledast W$ is irreducible.
\end{proof}

For example, $\mathsf L_8(f^3)=\{12\}$ and $\mathsf L_{24}(f^3)=\{8,9,10,11,12\}$.
For every odd prime $p$, Proposition~\ref{prop:chl} implies $\rho_\infty(f^p)\ge 4p/8=p/2$, whereas $\mathsf L_8(f^m)=\{4m\}$ for all $m\ge1$.
By Theorem~\ref{thm:nontransfer}, $\rho_\infty(f^m)\to\infty$ as $m\to\infty$ through all positive integers.

\begin{corollary}\label{cor:chl}
For every $n\ge0$ with $n\equiv2\pmod4$,
\[
 c(n)\equiv
 \begin{cases}
 32\pmod{64} & \text{if $n/2$ is a square},\\
 0\pmod{64} & \text{otherwise}.
 \end{cases}
\]
\end{corollary}
\begin{proof}
We separate the even and odd indices in the expansion of $U$ in \eqref{eq:jacobi-eta}.
Let $\Psi(t)=\sum_{j\ge0}t^{j(j+1)/2}$ and $U_0=\sum_{j\in\Z}q^{4j^2}$.
The even indices contribute $U_0$.
For $j\ge0$ the two indices $\pm(2j+1)$ contribute $-2q^{1+4j(j+1)}$.
Together with the second identity in \eqref{eq:jacobi-eta} at $4z$, this yields
\[
 U=U_0-2q\Psi(q^8),\qquad V=q^{1/2}\Psi(q^4).
\]
Since $f=U^2V^2$ by Proposition~\ref{prop:chl}, we have $q/f=\Psi(q^4)^{-2}U^{-2}$.
Expanding $(1-X)^{-2}=\sum_{k\ge0}(k+1)X^k$ with $X=2q\Psi(q^8)/U_0$, we obtain
\[
 \sum_{n\ge-1}c(n)q^{n+1}=\frac qf
 =\Psi(q^4)^{-2}\sum_{k\ge0}2^k(k+1)q^k\Psi(q^8)^k U_0^{-k-2}.
\]

For $c(4j+2)$ we need the powers $q^{4j+3}$ in $q/f$.
Since $U_0$, $\Psi(q^4)$ and $\Psi(q^8)$ are series in $q^4$ with constant term one, $q^{4j+3}$ can occur only for $k\equiv3\pmod4$.
For $k=3$ we have $2^k(k+1)=32$, and for $k\ge7$ we have $64\mid2^k$.
Thus it suffices to reduce $\Psi(q^8)^3/(\Psi(q^4)^2U_0^5)$ modulo $2$.
Since $U_0\equiv1\pmod2$ and $\Psi(t)^2\equiv\Psi(t^2)\pmod2$, we obtain
\[
 \sum_{j\ge0}c(4j+2)q^{4j+3}
 \equiv 32q^3\frac{\Psi(q^8)^3}{\Psi(q^4)^2 U_0^5}
 \equiv 32q^3\Psi(q^{16})\pmod{64}.
\]
For $n\equiv2\pmod4$, the power $q^{n+1}$ occurs in $q^3\Psi(q^{16})$ exactly once if $n=2(2j+1)^2$ for some $j\ge0$, and is absent otherwise.
Since $n/2$ is odd, this proves the congruence.
\end{proof}

\begin{remark}\label{rem:lattices-percolation}
In lattice coding, the flatness factor measures the deviation from uniformity of a Gaussian reduced modulo a lattice.
For an even $3$-modular lattice $\Lambda$, all squared norms are even integers and $\Lambda$ is isometric to $\sqrt3$ times its dual.
The flatness factor at standard deviation $\sigma>0$ is therefore $\epsilon_\Lambda(\sigma)=\Theta_\Lambda(2\pi\sigma^2/3)-1$, where $\Theta_\Lambda(y)=\sum_{v\in\Lambda}e^{-\pi y\|v\|^2}$ \cite{LLBS}.
For two such lattices $\Lambda_1,\Lambda_2$ of dimension $24$, let $r_i=|\{v\in\Lambda_i:\|v\|^2=2\}|$ and $s_i=|\{v\in\Lambda_i:\|v\|^2=4\}|$.
For $y>0$ the factorization of length two in Remark~\ref{rem:example} yields $bc=\eta(iy)^2\eta(3iy)^2$, where $b=\eta(iy)^3/\eta(3iy)$ and $c=\eta(3iy)^3/\eta(iy)$.
Let $A=\Theta_{A_2}(y)$, where $A_2$ is the hexagonal root lattice of minimum squared norm $2$.
By \cite[Proposition~2.2 and Theorem~2.3]{BBG}, $b^3+27c^3=A^3$.
Since $A^6-108(bc)^3=(b^3-27c^3)^2$, we have $0<t=(bc)^3/A^6\le1/108$.
Equality holds for $y=1/\sqrt3$, since $3y=1/y$ and $\eta(i/y)=\sqrt y\,\eta(iy)$ imply $b/c=y^{-2}=3$.
By Lin, Oggier and Sol\'e \cite{LOS}, $\Theta_{\Lambda_i}(y)/A^{12}$ is a polynomial in $t$ of degree at most two.
For $q=e^{-2\pi y}$ we have $A=1+6q+O(q^3)$ and $(bc)^3=q-6q^2+O(q^3)$, whence $A^{12}t=q+30q^2+O(q^3)$ and $A^{12}t^2=q^2+O(q^3)$.
Since $\Theta_{\Lambda_i}(y)=1+r_iq+s_iq^2+O(q^3)$, comparison through $q^2$ yields
\[
 \frac{\Theta_{\Lambda_1}(y)-\Theta_{\Lambda_2}(y)}{A^{12}t}
 =(1-30t)(r_1-r_2)+t(s_1-s_2).
\]
The right side is linear in $t$, with $t\to0$ as $y\to\infty$ and $t=1/108$ for $y=1/\sqrt3$.
Thus $\epsilon_{\Lambda_1}(\sigma)\le\epsilon_{\Lambda_2}(\sigma)$ for every $\sigma>0$ if and only if $r_1\le r_2$ and $78r_1+s_1\le78r_2+s_2$.

In critical site percolation on the triangular lattice, each site independently receives one of two colours, black or white, with equal probability.
Consider an annulus of radii $0<r<R$ in the limit as the mesh tends to zero.
Let $p_B$ denote the probability that a black path joins the two boundary circles and $p_{BW}$ the probability that both a black path and a white path join them.
For $z=i\pi/(3\log(R/r))$ and $x=e^{2\pi iz}$, let $Q=\eta_2\eta_3^2/(\eta_1\eta_6)$ as in the proof of Proposition~\ref{prop:bridge}.
Applying eta inversion to the formulae of Sun, Xu and Zhuang \cite[Theorem~1.1]{SXZ} and expanding the products at $z$ yields, as $R/r\downarrow1$,
\[
 p_B=\frac{\eta_1\eta_4}{\eta_2\eta_3}=1-x+O(x^4),\qquad
 p_{BW}=\frac{\eta_1}{Q}=1-2x+2x^3+O(x^4).
\]
By colour symmetry and inclusion-exclusion, the probability that neither colour crosses is $1-2p_B+p_{BW}\sim 2x^3\sim(1-p_{BW})^3/4$.
\end{remark}

\section*{Acknowledgements}
This work was supported by the National Natural Science Foundation of China (Grant No. 12671389).

\section*{Declaration of generative AI and AI-assisted technologies}
The authors used a large language model during the preparation of this manuscript for assistance with mathematical exploration, checking arguments, organization and language editing.
The authors are responsible for the mathematical statements, proofs, references and final text.

\end{document}